\documentclass[11pt,letterpaper]{amsart}

\usepackage{amsmath,amssymb,mathrsfs}
\usepackage{amsthm}
\usepackage{mathtools}
\usepackage[inner=3cm,outer=2cm,top=2cm,bottom=2cm,includeheadfoot]{geometry}
\usepackage{hyperref}
\hypersetup{hidelinks,
  pdftitle={Euler vortex patches beyond Dini regularity},
  pdfauthor={Juan Soler}}
\usepackage{enumitem}
\usepackage{cite}
\usepackage{microtype}
\usepackage[english]{babel}

\usepackage{xcolor}

\theoremstyle{plain}
\newtheorem{theorem}{Theorem}[section]
\newtheorem{lemma}[theorem]{Lemma}
\newtheorem{corollary}[theorem]{Corollary}
\newtheorem{proposition}[theorem]{Proposition}

\theoremstyle{remark}
\newtheorem{remark}[theorem]{Remark}

\newcommand{\RR}{\mathbb R}

\allowdisplaybreaks
\title[Euler vortex patches beyond Dini regularity]{Euler vortex patches beyond Dini regularity}

\author[Juan Soler]{Juan Soler}
\address{\sc J. Soler. Departamento de Matem\'atica Aplicada and Research Unit ``Modeling Nature'' (MNat), Facultad de Ciencias, Universidad de Granada, 18071 Granada, Spain}
\email{jsoler@ugr.es}

\begin{document}

\thanks{\textbf{Acknowledgment.}  This work has been partially supported by the State Research Agency of the Spanish Ministry of Science and FEDER-EU, project PID2022-137228OB-I00 (MICIU/AEI /10.13039/501100011033) and by Modeling Nature Research Unit.}

\begin{abstract}
We study how tangent oscillations across scales affect the evolution and stability of planar Euler vortex patches. We prove local well-posedness when the unit tangent in normalized arclength belongs to the critical Besov space $B^{1/p}_{p,1}$, $1<p<\infty$, allowing continuous but non-Dini tangents. A differentiation identity for the Cauchy singular integral yields a velocity-gradient bound and a lower bound for the lifespan depending only on the tangent norm; boundedness of this norm suffices for continuation. Small perturbations built from nested slope profiles with summable nonnegative amplitudes $a_j$ at scales $2^{-j}$ lie in the critical class. Both one-sided absolute Dini integrals at their transported accumulation point remain infinite for a short time if and only if $\sum_j j a_j=\infty$. In contrast, a single $C^1$ patch with tangent in every $B^{1/p}_{p,q}$, $1<p<\infty$, $1<q\le\infty$, has an unbounded initial velocity gradient. At any boundary in the critical class, smooth initial curves converging in $C^1$ up to reparametrization and in each weaker tangent space $B^{1/p}_{p,q}$, $q>1$, can separate by a fixed positive geometric distance at times tending to zero. Discontinuity also occurs at every time in a common short interval of positive times, even with uniformly bounded initial critical norms. Thus $q=1$ is the sharp summability threshold for velocity-gradient control and geometric continuous dependence within the critical Besov scale, without requiring Dini continuity of the tangent.
\end{abstract}
\maketitle
\section{Introduction and main results}\label{sec:introduction}

Consider the two-dimensional incompressible Euler equations in vorticity form
\begin{equation}\label{Euler}
\partial_t\omega+u\cdot\nabla\omega=0,\qquad
u=\nabla^\perp G*\omega,\qquad G(x)=-\frac1{2\pi}\log|x|,
\end{equation}
where $\nabla^\perp f=(\partial_2f,-\partial_1f)$, so that $K_{\rm BS}(x)=(-x_2,x_1)/(2\pi|x|^2)$ is the Biot--Savart kernel and $*$ denotes spatial convolution. For $\omega_0=\mathbf1_{\Omega_0}$ with $\Omega_0$ a bounded Jordan domain, Yudovich's theorem \cite{Y1963} gives a unique global bounded-vorticity solution. We write $X(t,x)$ for the associated flow, defined by $\partial_t X(t,x)=u(t,X(t,x))$ and $X(0,x)=x$. It transports the patch: $\omega(t)=\mathbf1_{\Omega_t}$, where $\Omega_t=X(t,\Omega_0)$. We denote its boundary by $\Gamma_t=\partial\Omega_t$ and study the regularity of this moving curve.

For $C^{1,\alpha}$ boundaries, $0<\alpha<1$, Chemin \cite{C1993} and Bertozzi and Constantin \cite{BC1993} proved global persistence. Kiselev and Luo \cite{KL2023} proved persistence in $W^{2,p}$ for $1<p<\infty$ and exhibited a $C^2$ patch whose curvature becomes unbounded immediately. At the level of the tangent, Lee \cite{Lee2025} obtained local well-posedness under assumptions on the modulus of continuity of the tangent. That work leaves open the question of persistence for arbitrary $C^1$ boundaries.

Which summability condition on the oscillations of the tangent suffices for local well-posedness? What remains of continuous dependence if we weaken this condition? Here the issue is not uniqueness of the bounded-vorticity solution, already ensured by Yudovich's theorem, but the stability of the interface as a differentiable curve. Our results show that summability across scales can ensure this stability even when the tangent fails to be Dini continuous, while weaker summability within the critical Besov scale can lead to failure of continuous dependence at positive times.

Our approach is based on the contour formulation of Zabusky, Hughes and Roberts \cite{ZHR1979}; for the classical theory see Bertozzi \cite{Bertozzi1991} and Majda and Bertozzi \cite{MB2002}.

Let $z(t,s)$ be a positively oriented parametrization of the boundary on
$\mathbb T_{2\pi}=\RR/(2\pi\mathbb Z)$, transported by the fluid velocity. By a regular $C^1$ parametrization we mean a $C^1$ embedding with nowhere vanishing derivative; positive orientation means counterclockwise orientation around the patch.
The Lagrangian parameter $s$ labels a fixed initial boundary point: $z(t,s)=X(t,z_0(s))$, where $z_0=z(0,\cdot)$. Write $B=\partial_s z$ for the
derivative of the parametrization and $U=B/|B|$ for the unit tangent as a function of $s$. Periodicity gives
$\int_{\mathbb T_{2\pi}}B(t,s)\,ds=0$. We use subscripts $s,t$ for partial derivatives and write $B_0=B(0,\cdot)$, also denoted by $B^0$ when comparing initial data. The quantity $|B|$ is the speed of the parametrization (the arclength density), so that the arclength element is $|B|\,ds$. The normalized arclength coordinate is $\xi=\frac{2\pi}{L(t)}\int_0^s|B(t,y)|\,dy$, where $L(t)=\int_0^{2\pi}|B(t,y)|\,dy$ is the boundary length. Unlike $s$, this coordinate generally changes along a fluid trajectory.

We formulate our regularity condition in terms of Besov spaces. For the characterization of Besov spaces by differences and the Littlewood--Paley decomposition, see Triebel \cite{Triebel1983} and Bahouri, Chemin and Danchin \cite[Chapter~2]{BCD2011}. We use the corresponding inhomogeneous spaces on the circle. For $1<p<\infty$, $0<\sigma<1$ and $1\le q<\infty$, an equivalent norm on the inhomogeneous periodic Besov space $B^\sigma_{p,q}(\mathbb T_{2\pi})$ is
\[
 \|f\|_{L^p}+\left(\int_0^\pi
 \left[h^{-\sigma}\|f(\cdot+h)-f(\cdot)\|_{L^p}\right]^q\frac{dh}{h}\right)^{1/q}.
\]
For $q=\infty$ the integral term is replaced by the supremum of the scaled differences over $0<h<\pi$. All $L^p$ norms of periodic functions are taken with respect to Lebesgue measure on one period. We abbreviate them by $\|\cdot\|_p$ (with the usual essential supremum for $p=\infty$), using the Euclidean pointwise norm for vector-valued functions. We use the notation
\[
 X_p=B^{1/p}_{p,1}(\mathbb T_{2\pi}),\qquad
 Y_{p,q}=B^{1/p}_{p,q}(\mathbb T_{2\pi}).
\]
In particular, the norm relevant to well-posedness is equivalent to
\[
 \|f\|_{L^p}+\int_0^\pi
 \frac{\|f(\cdot+h)-f(\cdot)\|_{L^p}}{h^{1+1/p}}\,dh.
\]
Our geometric hypothesis is that the unit tangent, as a function of normalized arclength, belongs to $X_p$. The smooth dyadic decomposition used in the proofs is described in Section~\ref{subsec:besov-spaces}. The exponent $1/p$ is critical in one dimension: a fixed smooth bump compressed to a small interval has uniformly bounded $X_p$ norm. The summability over scales in $X_p$ yields the continuous embedding $X_p\hookrightarrow C^0$.

For a continuous function $f$, write $\omega_f(r)=\sup_{d(s,y)\le r}|f(s)-f(y)|$, where $d(s,y)=d_{\mathbb T_{2\pi}}(s,y)$ is the geodesic distance on the parameter circle. Dini continuity requires $\int_0^1\omega_f(r)\,dr/r<\infty$. The difference norm above measures oscillations in $L^p$ rather than in the uniform norm. In particular, it can accommodate oscillations localized on small arcs even when the Dini integral diverges.

To illustrate this distinction, consider a superposition of localized profiles. Let $\vartheta$ be a smooth cutoff supported in $(-2,2)$, equal to one on $[-1,1]$, with $0\le\vartheta\le1$. For a summable sequence $a_j\ge0$, periodize
\[
 v(s)=\sum_{j\ge2}a_j\vartheta(2^js).
\]
The scaling estimate proved in Proposition~\ref{prop:critical-nondini} gives $\|v\|_{X_p}\le C_p\sum_j a_j$. At $s=0$, however, the contributions of the nested cutoffs accumulate: $v(0)-v(2^{-m})=\sum_{j>m}a_j$. Summing these increments over dyadic scales gives
\[
 \sum_{m\ge2}\sum_{j>m}a_j=\sum_{j>2}(j-2)a_j.
\]
This sum is a lower bound, up to a constant factor, for the Dini integral. Conversely, the modulus of the $j$th term is bounded by $Ca_j\min(1,2^jr)$; integrating the sum of these bounds shows that $v$ is Dini continuous precisely when $\sum_j j a_j<\infty$. Thus the critical norm can be controlled by $\sum_j a_j$ even when the Dini integral diverges.

Proposition~\ref{prop:critical-nondini} realizes the choice $a_j=j^{-2}$ as a perturbation of a smooth boundary. The dynamical question is whether the non-Dini modulus persists. Corollary~\ref{cor:persistent-nondini} shows that the tangent increments at the transported accumulation point remain comparable to $1/\log(e/r)$ for a positive time. Corollary~\ref{cor:persistent-tails} treats general nonnegative summable amplitudes.

A different example illustrates the role of the summability index $q$. The odd slope $\operatorname{sgn}(s)/\log(e/|s|)$ is continuous at zero if assigned the value zero there. Denote the slope multiplied by an even smooth cutoff, equal to one near zero, by $g_{\rm odd}$. Its scaled differences $h^{-1/p}\|g_{\rm odd}(\cdot+h)-g_{\rm odd}\|_p$ at $h=2^{-m}$ are comparable to $1/m$, as proved in Lemma~\ref{lem:odd-log-differences}. Thus $g_{\rm odd}\in Y_{p,q}$ for every $q>1$, but $g_{\rm odd}\notin X_p$. When this slope is used in a boundary graph, the contributions from either side of the origin to one component of the velocity gradient have the same sign. Proposition~\ref{prop:static-summability} computes the resulting divergence.

To prove well-posedness at this regularity, we rely on a differentiation identity for the Cauchy integral along the boundary. It transfers differentiation in the contour parameter to differentiation of the density, without differentiating the tangent itself. This gives a $W^{1,p}$ estimate from the $L^p$ estimate; real interpolation yields the bound in $X_p$. We first solve the equation in Lagrangian coordinates and then derive estimates in normalized arclength. To make the lifespan independent of the initial length and the chord--arc lower bound, we need a quantitative Cauchy estimate between distinct graph arcs, uniform even as the distance between the arcs tends to zero.

To study failure of continuous dependence, we place disjoint perturbations on one side of a marked point. Their effects on the initial rate of change of the tangent angle add across scales. By varying a single amplitude, we obtain separation at times tending to zero, or discontinuity at positive times with bounded initial critical norms. In both cases the separation survives orientation-preserving changes of parameter.

The critical Besov condition differs from the modulus-of-continuity assumptions in Lee \cite{Lee2025}. Theorem~1 of that work assumes that the initial parametrization and its periodic Hilbert transform belong to $C^{1,\varphi}$, meaning that their first derivatives have modulus of continuity bounded by a constant times $\varphi$. Here $\varphi$ satisfies conditions (A1)--(A3) of that paper; in particular, $\int_0^1\varphi(r)^\theta\,dr/r<\infty$ for some $0<\theta<1/2$. We specify the Hilbert transform convention in Section~\ref{subsec:besov-spaces}. Theorem~2 in the same paper imposes these conditions on the modulus $\psi(r)=\int_0^r\psi_0(v)\,dv/v$ induced by an initial tangent modulus $\psi_0$. The non-Dini examples above fall outside both of Lee's theorems. Conversely, Appendix~\ref{sec:modulus-comparison} gives a curve covered by both theorems whose intrinsic tangent lies outside every $X_p$.

This condition on the boundary tangent should be distinguished from Besov conditions on the ambient velocity or vorticity. For critical regularity and instability of the ambient Euler flow, see Vishik \cite{Vishik1998}, Bourgain and Li \cite{BL2015}, Elgindi and Masmoudi \cite{ElgindiMasmoudi2020} and Shikh Khalil \cite{ShikhKhalil2026}. For related contour estimates for generalized SQG patches, see Gancedo and Patel \cite{GancedoPatel2021}.

Maga\~na \cite[Theorems~1.1 and~1.2]{Magana2026} develops a unified Sobolev theory for radial stream-function kernels covering Euler, generalized SQG in the locally integrable range, and quasi-geostrophic shallow water. The results give local well-posedness for $H^3$ parametrizations and local existence in $H^2$ under a stronger integrability assumption on the kernel. Our focus is instead on the critical regularity of the tangent for Euler patches: a regular $H^2$ parametrization gives a $1/2$-H\"older unit tangent in normalized arclength, whereas the class considered here includes non-Dini tangents.

We now introduce the geometric quantities used in the main results. For a regular Jordan curve $\Gamma$, let $\tau_\Gamma$ denote its
positively oriented unit tangent in normalized arclength, based at a
chosen point of the curve. Here $\mathcal H^1$ denotes one-dimensional Hausdorff measure, which on a regular curve is arclength. With $L=\mathcal H^1(\Gamma)$, the normalized arclength parametrization has derivative $(L/2\pi)\tau_\Gamma$. Along the evolution we take the origin to be $z(t,0)$ and write $\gamma(t,\xi)$ for this parametrization, $\tau(t)=\tau_{\Gamma_t}$ and $L(t)=\mathcal H^1(\Gamma_t)$.
We define two intrinsic quantities
\begin{equation}\label{eq:intrinsic-ahlfors}
 \mathfrak A(\Gamma)=\sup_{x\in\RR^2,r>0}
 \frac{\mathcal H^1(\Gamma\cap B(x,r))}{r},\qquad
 \mathcal K_p(\Gamma)=\|\tau_\Gamma\|_{X_p}.
\end{equation}
Here $B(x,r)$ denotes the open disk of radius $r$ centered at $x$. The upper Ahlfors constant $\mathfrak A$ measures the amount of arclength in a disk relative to its radius. Changing the origin of arclength translates $\tau_\Gamma$ and leaves both quantities in \eqref{eq:intrinsic-ahlfors} unchanged. For brevity we set $\mathcal K_p(t)=\mathcal K_p(\Gamma_t)$. We summarize the main notation below.

\[
\begin{array}{ll}
 z(t,s),\ B=z_s,\ U=B/|B| & \text{Lagrangian parametrization, derivative and unit tangent},\\
 \gamma(t,\xi),\ \gamma_\xi=\ell \tau,\ \ell=L/(2\pi) & \text{normalized arclength parametrization and tangent},\\
 \mathcal K_p,\ \mathfrak A,\ \mathfrak c & \text{tangent norm, upper Ahlfors constant, chord--arc lower bound},\\
 \lambda=\operatorname{Lip}_x u & \text{Lipschitz seminorm of the velocity}.
\end{array}
\]
The spatial Lipschitz seminorm of $u$ is $\operatorname{Lip}_x u(t)=\sup_{x\ne y}|u(t,x)-u(t,y)|/|x-y|$. We write $Du=D_xu=(\partial_{x_j}u_i)_{i,j=1}^2$ for the spatial gradient of the velocity, understood in the weak sense when necessary. In $\|Du\|_{L^\infty}$ we take the essential supremum of the Euclidean operator norm.

The requirement $B_0\in X_p$ is a condition on the chosen initial parametrization, not on all parametrizations of the curve. If $\tau_{\Gamma_0}\in X_p$, normalized arclength at time zero is an admissible choice, since $B_0=(L_0/2\pi)\tau_{\Gamma_0}$. An arbitrary regular $C^1$ reparametrization need not preserve this regularity. We use $s$ and $y$ for Lagrangian parameters in the contour integral, reserving $\xi$ for normalized arclength.

In Lagrangian coordinates the boundary evolves according to
\begin{equation}\label{cd}
 \partial_tz(t,s)=\int_{\mathbb T_{2\pi}}G(z(t,s)-z(t,y))z_y(t,y)\,dy.
\end{equation}
For a smooth curve, differentiation with respect to $s$ gives
\begin{equation}\label{dcd}
 \partial_tB(t,s)=\operatorname{p.v.}\int_{\mathbb T_{2\pi}}
 (\nabla G(z(t,s)-z(t,y))\cdot B(t,s))B(t,y)\,dy.
\end{equation}
Here the principal value (p.v.) is the limit obtained by omitting $d(s,y)\le\delta$ and letting $\delta\downarrow0$. The differentiated equation is more singular than the original velocity integral. Section~\ref{sec:unified-cauchy} rewrites its right-hand side in terms of a Cauchy integral and shows that it defines a locally Lipschitz vector field in $X_p$.

For the local existence and stability results we also need a quantitative measure of the nondegeneracy of the parametrization. For a regular Lagrangian parametrization $z$, define the chord--arc lower bound
\[
 \mathfrak c[z]=\inf_{s\ne y}\frac{|z(s)-z(y)|}{d(s,y)}.
\]
A regular $C^1$ Jordan embedding has $\mathfrak c[z]>0$: this bound controls both local nondegeneracy and the separation of points with distant parameters. For a curve parametrized by normalized arclength, the corresponding chord--arc lower bound is $\mathfrak c[\gamma]$. We use the sum of the uniform norms of a map and its derivative as its $C^1$ norm. To compare the shapes of two curves rather than their parametrizations, we use the following geometric distance. For positively oriented Jordan curves with regular parametrizations $w_i$ and unit tangents $U_i=w_i'/|w_i'|$, set
\begin{equation}\label{eq:geometric-distance}
 d_{C^1}^{\rm geom}(\Gamma_1,\Gamma_2)=\inf_{\varphi\in\mathrm{Diff}_+^1(\mathbb T_{2\pi})}
 \bigl(\|w_1-w_2\circ\varphi\|_\infty+\|U_1-U_2\circ\varphi\|_\infty\bigr).
\end{equation}
Here $\mathrm{Diff}_+^1$ denotes the group of orientation-preserving circle diffeomorphisms. Inversion and composition give symmetry and the triangle inequality. The distance dominates the Hausdorff distance, so vanishing distance implies equality of the curves. Two positively oriented parametrizations of the same regular Jordan curve differ by an element of $\mathrm{Diff}_+^1$. Thus \eqref{eq:geometric-distance} defines a metric on positively oriented regular Jordan curves, independent of the parametrizations and marks. When we speak of $C^1$ approximation of curves below, regular parametrizations can be chosen to converge in the $C^1$ norm; in particular, this implies convergence in the geometric metric.

\begin{theorem}[Local well-posedness at the critical Besov index]\label{thm:critical-local}
Fix $1<p<\infty$ and let $z_0$ be a positively oriented regular $C^1$ Jordan embedding of $\mathbb T_{2\pi}$ with $B_0=\partial_s z_0\in X_p$. For some $T>0$, the contour equation \eqref{cd} has a unique solution in Lagrangian coordinates with initial contour $z_0$ such that $B\in C^1([0,T];X_p)$ and the chord--arc lower bound is uniformly positive on $[0,T]$. In particular, $|B|$ is bounded away from zero. The resulting contour is the boundary transported by the Yudovich flow, and $\sup_{0\le t\le T}\|Du(t)\|_{L^\infty(\RR^2)}<\infty$. In normalized arclength its unit tangent belongs to $C([0,T];X_p)$. If the initial unit tangent belongs to $X_p$ as a function of normalized arclength, choosing this parametrization at time zero gives $B_0=(L_0/2\pi)\tau_0\in X_p$.

Fix such a solution $z_*$ on $[0,T]$ and write $z^0=z(0,\cdot)$ and $z_*^0=z_*(0,\cdot)$ for the initial embeddings. If $|z^0(0)-z_*^0(0)|+\|\partial_s z^0-\partial_s z_*^0\|_{X_p}$ is sufficiently small, the corresponding solution exists on $[0,T]$ and satisfies
\[
 \sup_{t\le T}\bigl(\|B(t)-B_*(t)\|_{X_p}+\|z(t)-z_*(t)\|_{C^1}\bigr)
 \le C_T\bigl(|z^0(0)-z_*^0(0)|+\|\partial_s z^0-\partial_s z_*^0\|_{X_p}\bigr).
\]
If the initial marked points and lengths converge and the initial unit tangents converge in $X_p$ in normalized arclength, then the boundaries converge uniformly on $[0,T]$ in geometric $C^1$ distance. If the reference is smooth, one may prescribe any finite $T$.
\end{theorem}

The preceding theorem is formulated in a chosen parametrization. The next result gives conditions for continuation that depend only on the evolving curve or on the physical velocity. For a solution in Lagrangian coordinates, write
$\mathfrak c(t)=\mathfrak c[z(t)]$ and
$\lambda(t)=\operatorname{Lip}_x u(t)=\|Du(t)\|_\infty$. Below, $\Psi_p(K)=C_p(1+K)^{p+1}$ and $ t_p(K)=c_p(1+K)^{-(p+1)}$ for suitable constants $C_p,c_p>0$.

\begin{theorem}[Intrinsic continuation and lifespan]\label{thm:critical-continuation}
Fix $1<p<\infty$ and consider a solution as in Theorem~\ref{thm:critical-local} on $[0,T_*)$ with $T_*<\infty$. The following conditions are equivalent.
\begin{enumerate}[label=\textup{(\roman*)},leftmargin=*]
\item The solution extends across $T_*$ in the same class of Lagrangian embeddings with derivative in $X_p$.
\item $\inf_{t<T_*}\mathfrak c(t)\ge c_*>0$ and $\sup_{t<T_*}\|B(t)\|_{X_p}\le K_*<\infty$.
\item $\int_0^{T_*}\lambda(t)\,dt<\infty$.
\item $\sup_{t<T_*}\mathcal K_p(t)<\infty$.
\item $\sup_{t<T_*}\|B(t)\|_{X_p}<\infty$ and $\inf_{t<T_*,s}|B(t,s)|>0$.
\end{enumerate}
Without any further geometric assumptions, the gradient bound is $\lambda(t)\le\Psi_p(\mathcal K_p(t))$. In particular, $\int_0^{T_*}\Psi_p(\mathcal K_p(t))\,dt<\infty$ suffices for continuation.
The upper Ahlfors constant enters the sharper estimate
\[
 \lambda(t)\le D_p(\mathfrak A(\Gamma_t))(1+\mathcal K_p(t)),
\]
where $D_p$ is finite and nondecreasing. Every initial curve in the class of Theorem~\ref{thm:critical-local} with $\mathcal K_p\le K$ admits a solution in Lagrangian coordinates for at least $ t_p(K)$ when initially parametrized by normalized arclength. This time is independent of the initial length and chord--arc lower bound. If $T_*$ is a finite maximal time, then
\begin{equation}\label{eq:intrinsic-lifespan}
 T_*-t\ge t_p(\mathcal K_p(t)),\qquad
 1+\mathcal K_p(t)\ge (c_p/(T_*-t))^{1/(p+1)},
 \qquad \int_0^{T_*}\lambda(t)\,dt=\infty.
\end{equation}
In Lagrangian coordinates, either $\|B(t)\|_{X_p}$ is unbounded or the minimum of $|B|$ tends to zero along a sequence as $t\uparrow T_*$.

If $\sup_{t<T_*}\mathfrak A(\Gamma_t)\le A_*<\infty$, the condition $\int_0^{T_*}\mathcal K_p(t)\,dt<\infty$ suffices for continuation. In this case a finite maximal time satisfies
\[
 1+\mathcal K_p(t)\ge \frac{c_p(A_*)}{T_*-t}
\]
for some $c_p(A_*)>0$.

\end{theorem}

The continuity statement of Theorem~\ref{thm:critical-local} uses convergence in $X_p$. We now show that convergence in geometric $C^1$ and in each weaker Besov norm $Y_{p,q}$, $q>1$, is insufficient, even when the approximating curves are smooth.
\begin{theorem}[Failure of geometric continuity at weaker Besov summability]
\label{thm:main-instability}
Fix $1<p<\infty$ and a positively oriented regular $C^1$ Jordan curve $\Gamma_*^0$ with intrinsic unit tangent $\tau_*^0\in X_p$. Choose any $P\in\Gamma_*^0$ as the arclength origin. We denote the evolving boundary by $\Gamma_*(t)$ and use the same convention for the approximating curves. In each part below there is a sequence of smooth positively oriented regular Jordan curves whose initial marks converge to $P$ and whose lengths converge to the length of $\Gamma_*^0$. Their initial unit tangents in normalized arclength converge to $\tau_*^0$ in $C^0\cap Y_{p,q}$ for every $1<q\le\infty$. In particular the initial curves converge in $d_{C^1}^{\rm geom}$.
\begin{enumerate}[label=\textup{(\roman*)},leftmargin=*]
\item For the first sequence $\Gamma_N^0$ there are $ c_{\mathrm{sep}},\eta>0$ such that, at times $t_N= c_{\mathrm{sep}}/\log(N+1)\downarrow0$ and for all sufficiently large $N$,
\[
 d_{C^1}^{\rm geom}(\Gamma_N(t_N),\Gamma_*(t_N))\ge\eta.
\]
In local coordinates about $P$, the slopes of the evolved graphs differ by a fixed positive amount at a common abscissa, which may depend on $N$.
\item For the second sequence $\widehat\Gamma_N^0$ there is a time $t_0>0$ such that
\[
 \sup_N\mathcal K_p(\widehat\Gamma_N^0)<\infty,\qquad
 \liminf_{N\to\infty}\ \inf_{t\in[t_1,t_0]}
 d_{C^1}^{\rm geom}(\widehat\Gamma_N(t),\Gamma_*(t))>0
 \quad\text{for every }0<t_1\le t_0.
\]
Thus the solution map is discontinuous in geometric $C^1$ at every fixed time in $(0,t_0]$. The sequence is independent of $t_1$, although the lower bound may tend to zero with $t_1$.
\end{enumerate}
If the reference is smooth, one may choose each sequence independently of $(p,q)$ for $1<p<\infty$, $1<q\le\infty$. The critical bound in (ii) may depend on $p$. The approximating patches remain smooth for all time.
\end{theorem}

Theorem~\ref{thm:main-instability} concerns the dependence of the evolution on its initial curve. Whether an individual $C^1$ boundary can lose continuity of its tangent remains a separate question. The exponent in the lifespan bound of Theorem~\ref{thm:critical-continuation} is a sufficient one for each fixed $p$. We make no claim of optimality or uniformity as $p\to\infty$.

Section~\ref{sec:unified-cauchy} develops the Cauchy estimates. Section~\ref{sec:critical-material} uses them to construct the Lagrangian evolution and to follow the tangent near a non-Dini point. Section~\ref{sec:intrinsic-main} proves the gradient and continuation estimates. Section~\ref{sec:multiscale-instability} gives the two constructions in Theorem~\ref{thm:main-instability}.

\subsection{The critical class beyond Dini continuity}
We write $A\lesssim B$ for $A\le CB$ with a constant uniform in the variables under consideration, and $A\asymp B$ if $A\lesssim B$ and $B\lesssim A$. Subscripts indicate dependence when needed.

We first turn the nested scalar profile described above into the tangent of a closed curve. A compactly supported perturbation of a graph chart allows us to do this without changing the boundary away from that chart.
\begin{proposition}[Critical tangents without a Dini modulus]\label{prop:critical-nondini}
Arbitrarily close in $C^1$ to any smooth positively oriented regular Jordan curve there is a positively oriented regular $C^1$ Jordan curve $\Gamma$ with $\tau_\Gamma\in X_p$ for every $1<p<\infty$ and $\int_0^1\omega_{\tau_\Gamma}(r)\,dr/r=\infty$. The modulus $\omega_{\tau_\Gamma}$ is measured in normalized arclength.
\end{proposition}
\begin{proof}
Let $0\le\vartheta\le1$ be smooth, supported in $(-2,2)$ and identically one on $[-1,1]$. On a fixed coordinate circle, take the periodization of
\[
 v(s)=\sum_{j=2}^\infty j^{-2}\vartheta(2^j s).
\]
Scaling in the difference norm gives, uniformly in $j$, $\|\vartheta(2^j\cdot)\|_{B^\sigma_{p,1}}\le C(2^{-j/p}+2^{j(\sigma-1/p)})$ for $0<\sigma<1$. Thus $v\in X_p$ and the series converges uniformly. At $r_m=2^{-m}$, $\vartheta(2^jr_m)=1$ for $j\le m$ and vanishes for $j\ge m+1$. Hence
\[
 v(0)-v(r_m)=\sum_{j\ge m+1}j^{-2}\ge\frac1{m+1}.
\]
The nondecreasing modulus therefore satisfies $\omega_v(2^{-m})\gtrsim1/m$ and $\int_0^{1/4}\omega_v(r)\,dr/r=\infty$.

After a fixed rescaling of the graph abscissa if necessary, take a cutoff $\chi$ equal to one near zero and supported in a smooth graph chart of the chosen reference. Let $\zeta$ be a smooth function of integral one supported in that chart away from zero. Set $g=\chi(v-v(0))-d\zeta$, where $d=\int_{\RR}\chi(s)(v(s)-v(0))\,ds$. Its primitive $F(s)=\int_{-\infty}^s g(y)\,dy$ vanishes outside the chart. Add $\varepsilon F$ to the smooth graph height. For sufficiently small $\varepsilon>0$ the perturbed chart agrees with the original near its endpoints and the closed contour remains a regular Jordan embedding. The derivative of this parametrization belongs to $X_p$ by the product estimate and the smooth change of chart. Normalization of the derivative and the bi-Lipschitz change to normalized arclength preserve this membership (see Section~\ref{subsec:positive-arclength}), so $\tau_\Gamma\in X_p$.

On the subinterval where the local cutoff is one and the correction term vanishes, the slope difference between $0$ and $r_m$ has magnitude at least $\varepsilon/(m+1)-C r_m$ for the fixed positive perturbation amplitude $\varepsilon$. The unit-tangent map of the slope is bi-Lipschitz on the bounded slope range, and the arclength distance between these two points is at most $C r_m$. Thus the intrinsic tangent modulus is bounded below by $c\varepsilon/m$ at radii $C2^{-m}$ for all sufficiently large $m$. Summing on adjacent dyadic intervals proves divergence of its Dini integral. If any regular $C^1$ parametrization had a Dini derivative, division by its positive speed and composition with the bi-Lipschitz arclength change would give a Dini intrinsic unit tangent. Hence the obstruction is geometric.
\end{proof}

The resulting curve is smooth away from the accumulation point of the bumps. In Section~\ref{subsec:persistent-nondini} we follow this point along the flow and obtain two-sided bounds for the tangent increments there. For general summable amplitudes, the corresponding integral estimate survives even when the dyadic tails have large jumps.

\section{Cauchy singular integrals and the Euler contour equation}\label{sec:unified-cauchy}
\subsection{Functional spaces and norms}\label{subsec:besov-spaces}
We identify the plane with $\mathbb C$ via $(x_1,x_2)\leftrightarrow x_1+ix_2$; dot products are real Euclidean ones. On the parameter circle write $\delta_h f(s)=f(s+h)-f(s)$ and use Fourier coefficients $\widehat f(n)=(2\pi)^{-1}\int_0^{2\pi}f(s)e^{-ins}\,ds$. For $1<p<\infty$, $p'=p/(p-1)$ denotes the conjugate exponent. We fix a smooth inhomogeneous Littlewood--Paley partition of the Fourier modes, with $\Delta_0$ the low-frequency block and $\Delta_j$, $j\ge1$, supported at frequencies of order $2^j$. The Besov norm introduced in Section~\ref{sec:introduction} has the equivalent dyadic form
\[
 \|f\|_p+\int_0^\pi \frac{\|f(\cdot+h)-f(\cdot)\|_p}{h^{1+1/p}}\,dh
 \simeq\sum_{j\ge0}2^{j/p}\|\Delta_jf\|_p,
\]
(see \cite{Triebel1983,BCD2011}). We use the sum on the right as the norm on $X_p$. More generally, the $\ell^q$ norm of the sequence $\bigl(2^{j\sigma}\|\Delta_j f\|_p\bigr)_{j\ge0}$ defines the Besov norm on $B^\sigma_{p,q}$. We will use the dyadic form for truncation estimates and the difference form for products and localized profiles.

Bernstein's inequality on each block gives $\|\Delta_j f\|_\infty\le C_p2^{j/p}\|\Delta_j f\|_p$. Summability of the right-hand side gives uniform convergence of the dyadic series and the embedding $X_p\hookrightarrow C^0$. The difference identity $\delta_h(fg)=f(\cdot+h)\delta_hg+g\,\delta_hf$ yields
$\|fg\|_{X_p}\le C_p(\|f\|_\infty\|g\|_{X_p}
+\|g\|_\infty\|f\|_{X_p})$.
In particular, $X_p$ is an algebra. Trigonometric polynomials are dense in $X_p$, by summability of the dyadic tail.

The product estimate holds with $X_p$ replaced by $B^\theta_{p,1}$ for $0<\theta<1$. The periodic Hilbert transform $H$, with Fourier multiplier $-i\operatorname{sgn}(n)$ (zero at $n=0$), is bounded on each of these spaces since it commutes with the dyadic blocks and is bounded on $L^p$.

Write $V[z]$ for the contour velocity on the right-hand side of \eqref{cd}, and $\mathcal F_0(B)=\partial_sV[z]$ for its distributional derivative. The subscript $0$ denotes the Euler kernel without regularization. The field $\mathcal F_0$ is invariant under translations of the primitive.

\subsection{Cauchy estimates and the contour vector field}
\label{subsec:quantitative-cauchy}

We need bounds for the Cauchy operator itself and for its variation when the boundary changes. Both must hold with constants depending on the geometry, but not on derivatives of the tangent. Suppose that $z$ is a positively oriented Jordan $C^1$ embedding, $B=z_s$, and
\begin{equation}\label{eq:cauchy-geometry}
 c\,d(s,y)\le |z(s)-z(y)|,\qquad \|B\|_\infty\le M,
 \qquad c>0.
\end{equation}
In particular $|B|\ge c$. Define the Cauchy singular integral in the contour parameter (with no normalization factor)
\[
 \mathscr C_z f(s)=\operatorname{p.v.}\int_{\mathbb T_{2\pi}}
 \frac{B(y) f(y)}{z(s)-z(y)}\,dy.
\]
The principal value is defined by symmetric truncation in the Lagrangian parameter. We first define the operator on smooth densities and then extend it by continuity.

\begin{lemma}[Cauchy bounds and dependence on the embedding]
\label{lem:physical-cauchy-dependence}
Let $1<p<\infty$ and $0<\theta<1$. Suppose that $z,z_1,z_2$ are positively oriented regular $C^1$ Jordan embeddings satisfying \eqref{eq:cauchy-geometry} with the same constants $c,M$, and write $B_j=\partial_s z_j$. For
\[
 E=L^p,\qquad W^{1,p},\qquad\text{or}\qquad B^\theta_{p,1},
\]
the Cauchy operators satisfy
\begin{align*}
 \|\mathscr C_z f\|_E&\le C_E(c,M)\|f\|_E,\\
 \|(\mathscr C_{z_2}-\mathscr C_{z_1})f\|_E
 &\le C_E(c,M)\|B_2-B_1\|_\infty\|f\|_E.
\end{align*}
The constants depend only on $p,c,M$, and on $\theta$ in the Besov case. In particular, the bounds hold on $X_p$ without a prescribed modulus of continuity for the tangents.
\end{lemma}

\begin{proof}
If a disk of radius $r$ meets the curve at $z(s_0)$, its preimage lies in $d(s,s_0)\le 2r/c$. Hence the arclength of the curve in the disk is at most $4Mr/c$. David's theorem on regular curves \cite[Definition~1, Theorem~1 and its corollary]{David1984} bounds the spatial maximal Cauchy operator on $L^p(d\sigma)$ in terms of $p$ and this upper Ahlfors constant. The reduction on p.~158 of that paper includes curves parametrized on compact intervals. Applying the estimate to the complex density $Bf/|B|$ with respect to arclength and using $c\,ds\le d\sigma=|B|\,ds\le M\,ds$ gives
\begin{equation}\label{eq:cauchy-lp}
 \|\mathscr C_z f\|_p\le C_p(c,M)\|f\|_p.
\end{equation}

We record the sign of the principal value. Remove a disk of radius $\delta$ centered at $z(s)$ from the interior of the curve and integrate $d\eta/(z(s)-\eta)$ along the resulting boundary. For small $\delta$ the circle meets each local branch once, since the distance from $z(s)$ increases strictly along either branch near $s$. The clockwise circular arc contributes $i(\pi+o(1))$ by $C^1$ regularity. Cauchy's theorem therefore gives $\mathscr C_z1=-i\pi$ for spatial truncations. The two omitted parameter intervals have lengths $\delta/|B(s)|+o(\delta)$. The kernel size bound shows that replacing them by equal intervals changes the integral by $o(1)$. Subtracting $f(s)$ now gives, for smooth $f$,
\begin{equation}\label{eq:cauchy-cancelled-smooth}
 \mathscr C_zf=-i\pi f+\int\frac{B(y)[f(y)-f(s)]}{z(s)-z(y)}\,dy,
\end{equation}
with an absolutely convergent integral. For an arbitrary $L^p$ density we use the bounded operator obtained by density; the cancelled integral need not be absolutely convergent for such a density.

\smallskip\noindent\emph{Tangential differentiation and interpolation.} For smooth embeddings and smooth functions $f$, write the function, holomorphic off the curve,
\[
 H_f(w)=\int\frac{B(y)f(y)}{w-z(y)}\,dy.
\]
Integration by parts in the periodic parameter gives $H_f'(w)=H_{f'/B}(w)$. Taking the two boundary traces and averaging, the Plemelj jumps cancel and the chain rule yields
\begin{equation}\label{eq:cauchy-tangential-derivative}
 \partial_s\mathscr C_z f=B\mathscr C_z(f'/B).
\end{equation}
Thus \eqref{eq:cauchy-lp} and $c\le |B|\le M$ give a $W^{1,p}$ bound with constant $C_p(c,M)$, without differentiating $B$.

Now approximate a $C^1$ embedding $z$ in $C^1$ by smooth embeddings $z_n$. By \eqref{eq:cauchy-geometry} they have common bounds on the chord--arc constant and the parametrization speed for large $n$. In \eqref{eq:cauchy-cancelled-smooth} the contribution of $d(s,y)<\delta$ is bounded by $C\delta\|f'\|_\infty$, and the integrands converge uniformly off this strip. Thus $\mathscr C_{z_n}f\to\mathscr C_zf$ uniformly for every smooth $f$.

The uniform $L^p$ bound extends this convergence in $L^p$ to every fixed $L^p$ density. For smooth $f$ we also have $f'/B_n\to f'/B$ in $L^p$, whence
\[
 B_n\mathscr C_{z_n}(f'/B_n)\longrightarrow B\mathscr C_z(f'/B)\quad\text{in }L^p.
\]
Passing to the limit in distributions proves \eqref{eq:cauchy-tangential-derivative} for $z$ and smooth $f$. Density gives the identity and the estimate on $W^{1,p}$. Real interpolation, $(L^p,W^{1,p})_{\theta,1}=B^\theta_{p,1}$ for $0<\theta<1$ \cite{BerghLofstrom1976,Triebel1983}, yields
\begin{equation}\label{eq:cauchy-besov}
 \|\mathscr C_zf\|_{B^\theta_{p,1}}
 \le C_{p,\theta}(c,M)\|f\|_{B^\theta_{p,1}}.
\end{equation}

\smallskip\noindent\emph{Dependence on the embedding.}
We first estimate the difference of the operators in $L^p$ by deforming the contour with a complex parameter. The tangential differentiation identity will then give the difference bound in $W^{1,p}$. Put $d_0=\|B_2-B_1\|_\infty$. If $d_0=0$ the two Cauchy operators agree by translation invariance. Otherwise set $D=(z_2-z_1)/d_0$ and $z_\zeta=z_1+\zeta D$, with $\zeta\in\mathbb C$. Since $|D(s)-D(y)|\le d(s,y)$, each $|\zeta|<c/4$ gives a planar embedding with chord--arc lower bound $3c/4$ and parametrization speed at most $M+c/4$. The path $z_{u\zeta}$, $0\le u\le1$, preserves its orientation.

For smooth test functions $f,\eta$ put $P(\zeta)=\int(\mathscr C_{z_\zeta}f)(s)\overline{\eta(s)}\,ds$. In \eqref{eq:cauchy-cancelled-smooth} the integrand of the remainder is holomorphic off the diagonal and is bounded by $C(c,M)\|f'\|_\infty$ throughout the disk. Morera's theorem and Fubini's theorem therefore give holomorphy of $P$. By \eqref{eq:cauchy-lp}, $|P(\zeta)|\le L_p\|f\|_p\|\eta\|_{p'}$ with $L_p$ depending only on $p,c,M$. Cauchy's formula on circles of radius $c/16$ about $u\in[0,c/8]$ gives
\[
 |P'(u)|\le (16L_p/c)\|f\|_p\|\eta\|_{p'}.
\]
When $d_0\le c/8$, integration from $0$ to $d_0$ and $z_{d_0}=z_2$ give the claimed $L^p$ difference estimate by duality. When $d_0>c/8$, apply \eqref{eq:cauchy-lp} to the two original curves and use $1<8d_0/c$. Density gives the estimate for all $f\in L^p$.

Subtracting \eqref{eq:cauchy-tangential-derivative} gives
\begin{align*}
 \partial_s(\mathscr C_{z_2}-\mathscr C_{z_1})f
 &=(B_2-B_1)\mathscr C_{z_2}(f'/B_2)\\
 &\quad+B_1(\mathscr C_{z_2}-\mathscr C_{z_1})(f'/B_2)\\
 &\quad+B_1\mathscr C_{z_1}\bigl[f'(B_2^{-1}-B_1^{-1})\bigr].
\end{align*}
The $L^p$ bounds and $\|B_2^{-1}-B_1^{-1}\|_\infty\le c^{-2}d_0$ control the right-hand side by $C_p(c,M)d_0\|f'\|_p$. Together with the preceding $L^p$ difference estimate, this proves the Lipschitz bound on $W^{1,p}$. Interpolating the two operator bounds preserves the factor $d_0$ and yields
\begin{equation}\label{eq:cauchy-besov-lipschitz}
 \|(\mathscr C_{z_2}-\mathscr C_{z_1})f\|_{B^\theta_{p,1}}
 \le C_{p,\theta}(c,M)\|B_2-B_1\|_\infty\|f\|_{B^\theta_{p,1}}.
\end{equation}

\end{proof}

We now apply these estimates to the Euler contour equation. For smooth embeddings, differentiating the contour velocity with respect to $s$ gives
\[
 \mathcal F_0(B)=-\frac1{2\pi}\operatorname{p.v.}\int
 \operatorname{Re}\frac{B(s)}{z(s)-z(y)}\,B(y)\,dy.
\]
Writing the real part as half the sum with its conjugate and using $\mathscr C_z1=-i\pi$ gives the exact representation
\begin{equation}\label{eq:cauchy-euler-vector-field}
 \mathcal F_0(B)=\frac{i}{4}B-\frac1{4\pi}\overline B\,
 \overline{\mathscr C_z(\overline B/B)}.
\end{equation}
Here the bar denotes complex conjugation and we write $g_B=\bar B/B$. The first term is $-B\mathscr C_z1/(4\pi)$. On the unit circle, $B=ie^{is}$ and $g_B=-e^{-2is}$, so $\mathscr C_zg_B=i\pi g_B$. We recover $B_t=iB/2$, as required for a circular patch of unit vorticity.

The formula extends to $B\in X_p$ by approximation. Take smooth mean-zero $B_j\to B$ in $X_p$ and choose primitives $z_j$ with the same mean as $z$. The embeddings converge in $C^1$ and have common bounds on the chord--arc constant and the parametrization speed. Their contour velocities $V[z_j]$ converge uniformly to $V[z]$. The part with parameter distance less than $\delta$ is uniformly bounded by $C\delta(1+|\log\delta|)$, and away from the diagonal the kernels and densities converge uniformly. The right-hand side of \eqref{eq:cauchy-euler-vector-field} converges in $X_p$ by \eqref{eq:cauchy-besov-lipschitz} and the Besov product and composition estimates. Testing $\partial_sV[z_j]$ against a smooth periodic test function and integrating by parts identifies that limit with $\partial_sV[z]$ in distributions. Thus the derivative of the contour velocity with respect to $s$ lies in $X_p$, has zero mean, and is given by \eqref{eq:cauchy-euler-vector-field}.

For $1/p\le\theta<1$ we write $X_p^\theta=B^\theta_{p,1}$, so that $X_p^{1/p}=X_p$. Extend $v\mapsto\bar v/v$ from $c\le |v|\le M$ to a smooth map $g_{\rm ext}$ on the plane with bounded first and second derivatives. The difference norm gives $\|g_B\|_{X_p^\theta}\le C(c,M)(1+\|B\|_{X_p^\theta})$. For two fields write
\[
 g_{B_1}-g_{B_2}=\int_0^1 Dg_{\rm ext}\bigl(B_2+r(B_1-B_2)\bigr)[B_1-B_2]\,dr.
\]
This extension avoids a singularity if the segment joining $B_1$ and $B_2$ passes through zero. Applying the product estimate to the integrand gives local Lipschitz continuity on bounded subsets of $X_p^\theta$ with the stated bounds on the parametrization speed. Combining this with \eqref{eq:cauchy-besov}--\eqref{eq:cauchy-euler-vector-field} and $X_p\hookrightarrow C^0$ yields
\begin{align}
 \|\mathcal F_0(B)\|_{X_p}&\le C_p(c,M)(1+\|B\|_{X_p})^2,\label{eq:cauchy-physical-size}\\
 \|\mathcal F_0(B_1)-\mathcal F_0(B_2)\|_{X_p}
 &\le C_p(c,K)\|B_1-B_2\|_{X_p},\label{eq:cauchy-physical-lip}
\end{align}
where in the second estimate both embeddings have chord--arc lower bound $c$ and $\|B_j\|_{X_p}\le K$. For $1/p<\theta<1$ the same formula defines a locally Lipschitz field on $X_p^\theta$ that agrees there with the critical field.

Along a Lagrangian trajectory, at any time when the fluid velocity is Lipschitz, write $\lambda(t)=\operatorname{Lip}_x u(t)$. The restriction of the velocity to the contour is differentiable in $s$, by the identity just proved, so difference quotients of $z_t=u\circ z$ give $|B_t(s)|\le\lambda(t)|B(s)|$. Formula \eqref{eq:cauchy-euler-vector-field} then implies
\[
 \|\mathscr C_z g_B\|_\infty\le \pi+4\pi\lambda(t).
\]
By the tame product bound and \eqref{eq:cauchy-besov}, for every $1/p\le\theta<1$ for which the contour derivative lies in $X_p^\theta$ we obtain
\begin{equation}\label{eq:cauchy-physical-tame}
 \|B_t(t)\|_{X_p^\theta}\le C_{p,\theta}(c,M)(1+\lambda(t))(1+\|B(t)\|_{X_p^\theta}).
\end{equation}
In addition, if $\|B\|_{X_p}\le K$, the $X_p$ bound for $\mathscr C_zg_B$ controls its uniform norm by $C_p(c,K)$, and the same product estimate gives
\begin{equation}\label{eq:cauchy-higher-tame}
 \|\mathcal F_0(B)\|_{X_p^\theta}\le C_{p,\theta}(c,K)(1+\|B\|_{X_p^\theta}),\qquad 1/p<\theta<1.
\end{equation}
The two estimates serve different purposes. We use \eqref{eq:cauchy-higher-tame} to propagate higher norms of smooth approximations using only a critical bound. For continuation we use \eqref{eq:cauchy-physical-tame}, whose coefficient depends on the instantaneous Lipschitz seminorm of the velocity. Proposition~\ref{prop:intrinsic-critical-gradient} bounds this seminorm directly on a fixed curve, independently of the evolution argument.

\section{Critical Lagrangian evolution and geometric stability}\label{sec:critical-material}

\subsection{Local existence and identification with the Euler flow}
The operator bounds give a Banach-space ordinary differential equation for $B$. We solve this equation first and then identify its primitive with the boundary transported by the Yudovich flow. This separates existence for the contour equation from the physical interpretation of the solution.
\begin{proof}[Local existence in Theorem~\ref{thm:critical-local}]
On the closed subspace of zero-mean functions in $X_p$, we solve $B_t=\mathcal F_0(B)$ using \eqref{eq:cauchy-physical-size}--\eqref{eq:cauchy-physical-lip}. The field has zero mean by periodicity of $V[z]$. Choose a ball of radius $r_*>0$ about $B_0$ in $X_p$ so small that its periodic primitives, up to translations, are positively oriented embeddings with a common positive chord--arc lower bound and uniformly bounded parametrization speed. This is possible by the embedding into $C^0$ and the estimate on chord differences by the uniform derivative difference. On this ball the field has size bound $M_*$ and Lipschitz constant $L_*$. Choose $T>0$ with $M_*T<r_*/2$ and $L_*T<1/2$. Picard's theorem gives the unique $C^1$ solution of the derivative equation on $[0,T]$.

Let $\widetilde z(t)$ be the zero-mean periodic primitive, and use $\langle f\rangle=(2\pi)^{-1}\int_{\mathbb T_{2\pi}}f(s)\,ds$. Restore translations by
\[
 z(t)=\widetilde z(t)+\langle z_0\rangle+\int_0^t\langle V[\widetilde z(t')]\rangle\,dt'.
\]
The logarithmic kernel estimate in Section~\ref{sec:unified-cauchy} gives continuity of $t\mapsto V[\widetilde z(t)]$ in $C^0$. The derivative $\partial_s V[\widetilde z]=\mathcal F_0(B(t))$ is continuous in $X_p$ by \eqref{eq:cauchy-physical-lip}. Thus $\partial_t\widetilde z$ and $V[\widetilde z]$ have the same spatial derivative. Since $\widetilde z$ has zero mean, the formula for $z$ gives $\partial_t z=V[\widetilde z]=V[z]$.

To identify this contour with the physical boundary, take smooth zero-mean derivatives $B_{0,n}\to B_0$ in $X_p$ and choose primitives with the original mean. For large $n$ the derivatives start within $r_*/4$ of $B_0$. Since $M_*T<r_*/2$, the same Picard argument applies on $[0,T]$. Gronwall's inequality gives convergence in $C([0,T];X_p)$ for the derivatives, and reconstruction gives convergence in $C([0,T];C^1)$ for the contours. For smooth initial data the classical patch evolution \cite{BC1993,C1993} solves the contour equation and agrees with this solution by uniqueness.

The domains lie in a common ball, the winding numbers of their boundaries stabilize at every point off the limiting boundary, and the limiting boundary has area zero. Hence the initial indicators converge in $L^1$. Appendix~\ref{supp:ambient} gives local uniform convergence of the Yudovich flows. Composing with the initial embeddings identifies $z(t,s)$ with the trajectory of the initial boundary point $z_0(s)$ for each $s$.

The change to normalized arclength established below gives a unit tangent continuous in time with values in $X_p$. Proposition~\ref{prop:intrinsic-critical-gradient} then bounds the ambient gradient on $[0,T]$, so that the physical flow is bi-Lipschitz there. We next prove stability on compact intervals of existence.
\end{proof}

\subsection{Stability of critical trajectories}
\label{subsec:critical-trajectory-stability}

The equation for the derivative is invariant under translations of the curve. To control the position as well as the derivative, we now keep track of the marked point. Write
\[
 \mathcal E_p=\mathbb C\times Z_p,\qquad
 Z_p=\{B\in X_p:\,\textstyle\int_{\mathbb T_{2\pi}}B=0\},
\]
identifying $(a,B)$ with the primitive $z(s)=a+\int_0^sB(v)\,dv$. We equip $\mathcal E_p$ with the norm $|a|+\|B\|_{X_p}$. The open set of positively oriented regular embeddings in $\mathcal E_p$ is denoted $\mathcal O_p$.

\begin{proposition}[Continuous dependence near a critical trajectory]
\label{prop:positive-critical-stability}
Let $z_*$ be a solution as in Theorem~\ref{thm:critical-local} on a compact interval $[0,T]$. There are $\varepsilon_T,L_T,C_T>0$ such that for initial data $(a^0,B^0)\in\mathcal O_p$ with
\[
 |a^0-a_*^0|+\|B^0-B_*^0\|_{X_p}<\varepsilon_T,
\]
the corresponding contour solution exists throughout $[0,T]$ and
\begin{align}
 \sup_{0\le t\le T}\|B(t)-B_*(t)\|_{X_p}
 &\le e^{L_TT}\|B^0-B_*^0\|_{X_p},\label{eq:positive-stability-B}\\
 \sup_{0\le t\le T}\|z(t)-z_*(t)\|_{C^1}
 &\le C_T\bigl(|a^0-a_*^0|+\|B^0-B_*^0\|_{X_p}\bigr).\label{eq:positive-stability-z}
\end{align}
The constants depend on the fixed critical trajectory but not on higher derivatives of the perturbation. In particular, a smooth reference permits this comparison on each prescribed finite interval $[0,T]$.
\end{proposition}
\begin{proof}
Put $c_*=\min_{t\le T}\mathfrak c[z_*(t)]>0$ and $R=1+\max_{t\le T}\|B_*(t)\|_{X_p}$. If $C_p$ is the embedding constant for $X_p\hookrightarrow C^0$, then
\[
 |\mathfrak c[z]-\mathfrak c[z_*]|\le\|B-B_*\|_\infty\le C_p\|B-B_*\|_{X_p}.
\]
Choose $0<\delta_T<\min(1,c_*/(2C_p))$. As long as $\|B(t)-B_*(t)\|_{X_p}<\delta_T$, both curves have chord--arc lower bound $c_*/2$ and both critical norms are at most $R$. By \eqref{eq:cauchy-physical-lip} there is a common Lipschitz constant $L_T$ such that
\[
 \|B(t)-B_*(t)\|_{X_p}\le\|B^0-B_*^0\|_{X_p}
 +L_T\int_0^t\|B(t')-B_*(t')\|_{X_p}\,dt'.
\]
For $\|B^0-B_*^0\|_{X_p}\le\frac12\delta_T e^{-L_TT}$, Gronwall's inequality gives the first estimate and keeps the difference at most $\delta_T/2$. If the solution ended before $T$, the bound on $\mathcal F_0$ would give a strong limit in $X_p$ with chord--arc lower bound $c_*/2$. Local existence at that limit would extend the solution. This proves existence on $[0,T]$.

To estimate the contour velocity in the uniform norm, write
\[
 V[z](s)=-\frac1{2\pi}\int_{\mathbb T_{2\pi}}
 \log|z(s)-z(y)|B(y)\,dy.
\]
The logarithmic kernel is uniformly integrable under the common bounds on the chord--arc constant and the parametrization speed. The difference of the logarithmic kernels is bounded in absolute value by $c^{-1}\|B_1-B_2\|_\infty$. Thus
\[
 |a(t)-a_*(t)|\le |a^0-a_*^0|+V_T\int_0^t\|B(t')-B_*(t')\|_\infty\,dt'.
\]
The formula $z(s)=a+\int_0^sB$ and the critical embedding give~\eqref{eq:positive-stability-z}.
\end{proof}

\subsection{Normalized arclength and intrinsic stability}
\label{subsec:positive-arclength}

The Lagrangian estimates control the derivative of the contour in a fixed parameter. To obtain the intrinsic statements of Theorem~\ref{thm:critical-local}, we must also control the change to normalized arclength. Let $z$ be a regular embedding with $B=z_s$ and length $L=\int_0^{2\pi}|B(s)|\,ds$. Define
\begin{equation}\label{eq:positive-arc-map}
 \phi(s)=\frac{2\pi}{L}\int_0^s|B(v)|\,dv,
 \qquad U(s)=\frac{B(s)}{|B(s)|},\qquad \tau=U\circ\phi^{-1}.
\end{equation}
The map $\phi$ and its inverse are $C^1$ bi-Lipschitz. Composition by a bi-Lipschitz $C^1$ circle diffeomorphism acts boundedly on $B^\sigma_{p,q}$ for $0<\sigma<1$, by interpolation of the $L^p$ change of variables with the $W^{1,p}$ chain rule. The normalization $B\mapsto B/|B|$ is locally continuous on $X_p$ for nonvanishing $B$.

\begin{lemma}[Continuity of intrinsic normalization]
\label{lem:positive-arc-normalization}
Let $J$ be a compact time interval, and let $B_*(t)\in X_p$ depend continuously on $t\in J$ with a uniform positive lower bound on $|B|$. If $B_n(t)$ are derivatives of regular parametrizations such that
\[
 \sup_{t\in J}\bigl(\|B_n(t)-B_*(t)\|_{C^0}
 +\|B_n(t)-B_*(t)\|_{B^{1/p}_{p,q}}\bigr)\longrightarrow0,
\]
for fixed $1\le q\le\infty$, then the lengths converge uniformly and the normalized arclength unit tangents converge to those of the reference in $C^0\cap B^{1/p}_{p,q}$, uniformly on $J$. For $q=1$ the conclusion is convergence in $X_p$.
\end{lemma}
\begin{proof}
The lengths converge uniformly on $J$. By \eqref{eq:positive-arc-map}, $\phi_n\to\phi_*$ in $C^1$ uniformly on $J$. The inverse maps also converge in $C^1$, since the inverse derivatives are reciprocals of $\phi_n'\circ\phi_n^{-1}$ and the reference family is equicontinuous. Smooth composition gives convergence of $U_n=B_n/|B_n|$ in $C^0\cap B^{1/p}_{p,q}$, and the pullbacks by $\phi_n^{-1}$ are uniformly bounded on this Besov space. Write
\[
 \tau_n-\tau_*=(U_n-U_*)\circ\phi_n^{-1}
  +U_*\circ\phi_n^{-1}-U_*\circ\phi_*^{-1}.
\]
The first term tends to zero. For the second, approximate the compact family $\{U_*(t):t\in J\}$ by finitely many smooth functions in $X_p$. Their compositions converge in $W^{1,p}$ and hence in the required Besov norm. Uniform operator bounds make the approximation error arbitrarily small. This also handles $q=\infty$ without asserting density of smooth functions in the entire $B^{1/p}_{p,\infty}$ class.
\end{proof}

\begin{corollary}[Intrinsic continuous dependence]\label{cor:intrinsic-continuity}
Suppose the initial marked points and lengths converge and the initial unit tangents converge in $X_p$ as functions of normalized arclength. Then the corresponding evolving boundaries converge on every compact subinterval of the reference critical lifespan in geometric $C^1$ distance, and their unit tangents in normalized arclength converge uniformly in $X_p$. Near a smooth reference, the same holds on any prescribed finite time interval.
\end{corollary}
\begin{proof}
In initial normalized arclength, $B^0=(L/2\pi)\tau^0$. The assumptions therefore give convergence of the derivatives in $X_p$ and of the additive constants. Proposition~\ref{prop:positive-critical-stability} yields uniform convergence in $X_p$ for the contour derivatives and in $C^1$ for the embeddings. Taking the identity diffeomorphism in \eqref{eq:geometric-distance} bounds the geometric distance. Lemma~\ref{lem:positive-arc-normalization} with $q=1$ gives convergence of the intrinsic tangents.
\end{proof}

\subsection{Propagation of local H\"older regularity}\label{subsec:local-holder}

For $0<\alpha<1$, we use $C^\alpha=C^{0,\alpha}$ with norm $\|f\|_\infty+[f]_\alpha$, where $[f]_\alpha=\sup_{s\ne y}|f(s)-f(y)|/d(s,y)^\alpha$. The notation $C^{0,1}([0,T];C^\alpha)$ means Lipschitz continuity in time with values in this space. Danchin \cite{Danchin1997} studied propagation of boundary regularity away from a closed singular set transported by the flow. Here a fixed cutoff in the Lagrangian parameter suffices to isolate the regular part of a critical boundary.

\begin{corollary}[Local H\"older regularity along transported arcs]\label{cor:local-holder}
Let $z$ be a solution as in Theorem~\ref{thm:critical-local} on $[0,T]$. Fix $0<\alpha<1$ and a smooth cutoff $0\le\zeta\le1$ on the parameter circle. If $\zeta B(0)\in C^\alpha$, then $\zeta B\in C^{0,1}([0,T];C^\alpha)$ and
\begin{equation}\label{eq:local-holder-bound}
 1+\|\zeta B(t)\|_{C^\alpha}
 \le (1+\|\zeta B(0)\|_{C^\alpha})e^{C_{T,\zeta,\alpha}t},\qquad 0\le t\le T.
\end{equation}
Given uniform geometric bounds $c,M$ as in \eqref{eq:cauchy-geometry} and $\sup_{[0,T]}\|B(t)\|_{X_p}\le K$, the exponent constant can be chosen in terms of $p,\alpha,c,M,K$ and $\|\zeta\|_{C^1}$. In particular, if the initial boundary is locally $C^{1,\alpha}$ on a relatively open arc, its transported arc remains locally $C^{1,\alpha}$, uniformly on compact time intervals and compact subarcs of the initial arc. The same conclusion holds away from any finite set of exceptional initial points.
\end{corollary}
\begin{proof}
Write $k_z(s,y)=B(y)/(z(s)-z(y))$. With the geometric bounds $c,M$ of \eqref{eq:cauchy-geometry}, if $h=d(s,s')$ and $d(s,y)>2h$, then
\[
 |k_z(s,y)|\le C/d(s,y),\qquad
 |k_z(s',y)-k_z(s,y)|\le Ch/d(s,y)^2.
\]
The signed integral has the following uniform bound
\begin{equation}\label{eq:local-signed-constant}
 \sup_{s,\,0<r<\pi}\left|\int_{d(s,y)>r} k_z(s,y)\,dy\right|\le C(c,M).
\end{equation}
Set $J=\{y:d(s,y)<r\}$, $I=\{x:d(s,x)<r/2\}$ and $F(x)=\int_{J^c}k_z(x,y)\,dy$ for $x\in I$.
The kernel difference gives $|F(s)-F(x)|\le C d(s,x)\int_r^\pi u^{-2}\,du\le C$.

On $I$, the separated integral agrees almost everywhere with $\mathscr C_z1-\mathscr C_z\mathbf 1_J$. The $L^2$ operator on $\mathbf 1_{J^c}$ agrees there with its integral off the support, by smooth approximation. Averaging over $I$, using $\mathscr C_z1=-i\pi$ and \eqref{eq:cauchy-lp} at $p=2$, gives
\[
 |F(s)|\le C+\pi+|I|^{-1/2}\|\mathscr C_z\mathbf 1_J\|_2
 \le C+\pi+\sqrt2\,\|\mathscr C_z\|_{L^2\to L^2}.
\]
This proves \eqref{eq:local-signed-constant} for every $s$ and $r$.

\smallskip\noindent\emph{H\"older estimates and localization.} For $f\in C^\alpha$ formula \eqref{eq:cauchy-cancelled-smooth} converges absolutely after subtraction and controls the uniform norm. Take $s'=s+h$ in a circular lift, $0<h<\pi/8$, and split the two cancelled integrals into $d(s,y)\le2h$ and its complement. The near terms are bounded by $C[f]_\alpha h^\alpha$ since $d(s',y)\le3h$ there. On the complement the kernel difference, multiplied by $f(y)-f(s)$, is bounded after integration by $C[f]_\alpha h\int_{2h}^{\pi}r^{\alpha-2}\,dr$. The remaining term is $f(s)-f(s')$ times the signed integral of $k_z(s',y)$ on that complement. This integral is bounded by \eqref{eq:local-signed-constant}, since its domain differs from $d(s',y)>h$ only within $h\le d(s',y)\le3h$. The term $-i\pi f$ and large increments are controlled directly. This proves $\|\mathscr C_z f\|_{C^\alpha}\le C\|f\|_{C^\alpha}$.

To localize the estimate, use the commutator identity
\[
 \zeta\mathscr C_z f=\mathscr C_z(\zeta f)+R_{z,\zeta}f,\qquad
 R_{z,\zeta}f(s)=\int k_z(s,y)(\zeta(s)-\zeta(y))f(y)\,dy.
\]
The integral is absolutely convergent. The same near--far splitting bounds the near terms in its increment by $C_\zeta\|f\|_\infty h$.

On the complement both the kernel difference times $\zeta(s)-\zeta(y)$ and the cutoff increment times $k_z(s',y)$ are bounded by $C_\zeta h/d(s,y)$ before multiplication by $f(y)$. Consequently the increment is at most $C_\zeta\|f\|_\infty h(1+\log(\pi/h))$, which is bounded by $C_{\zeta,\alpha}\|f\|_\infty h^\alpha$. We conclude that
\begin{equation}\label{eq:local-cauchy-holder}
 \|\zeta\mathscr C_z f\|_{C^\alpha}
 \le C_{\zeta,\alpha}\bigl(\|\zeta f\|_{C^\alpha}+\|f\|_\infty\bigr).
\end{equation}
These identities hold for $f\in X_p$ with $\zeta f\in C^\alpha$. The commutator identity passes from smooth densities by convergence in $X_p$ and uniformly. For $\zeta f\in X_p\cap C^\alpha$, smooth convolutions converge in $X_p$, have bounded $C^\alpha$ norms and converge pointwise in the cancelled integral by domination by $C d(s,y)^{\alpha-1}$. This identifies the cancelled formula with the critical operator.

The same calculation gives Lipschitz dependence of the commutator on the geometry. If $z_1,z_2$ have the same bounds $c,M$, write $d_0=\|B_2-B_1\|_\infty$ and $k=k_{z_2}-k_{z_1}$. Then $|k(s,y)|\le C d_0/d(s,y)$ and, for $d(s,y)>2h$,
\[
 |k(s',y)-k(s,y)|\le C d_0 h/d(s,y)^2.
\]
For each curve the kernel increment equals $-B(y)(z(s')-z(s))/[(z(s')-z(y))(z(s)-z(y))]$. Subtract the two expressions, using the bound $d_0 d(u,v)$ on differences of corresponding chords. Applying the same cutoff estimate to $k$ gives
\[
 \|(R_{z_2,\zeta}-R_{z_1,\zeta})f\|_{C^\alpha}
 \le C_{\alpha}(c,M)\|\zeta'\|_\infty d_0\|f\|_\infty.
\]

Apply \eqref{eq:local-cauchy-holder} to $g_B=\overline B/B$ in \eqref{eq:cauchy-euler-vector-field}. For any bounded field $b$,
\[
 \zeta(s)|b(s)-b(y)|
 \le [\zeta b]_{\alpha}d(s,y)^\alpha
       +\|\zeta'\|_\infty\|b\|_\infty d(s,y).
\]
Using this inequality for products of bounded fields and for the smooth map $B\mapsto\overline B/B$ on the range $c\le|B|\le M$ gives
\[
 \|\zeta g_B\|_{C^\alpha}\le C(1+\|\zeta B\|_{C^\alpha}).
\]
The unweighted norm $\|\mathscr C_z g_B\|_\infty$ is bounded by the critical Cauchy estimate and the product and composition estimates in $X_p$. Combining these bounds with the exact formula for $B_t$ gives
\begin{equation}\label{eq:local-holder-field}
 \|\zeta\mathcal F_0(B)\|_{C^\alpha}
 \le C(1+\|\zeta B\|_{C^\alpha}).
\end{equation}

\smallskip\noindent\emph{Propagation by approximation.} Let $B_{0,n}=\rho_n*B(0)$, where $\rho_n$ are periodic mollifiers obtained by rescaling a fixed nonnegative smooth kernel of mass one to widths tending to zero. These convolutions preserve the zero mean. The initial localized norms are uniformly bounded. In fact,
\[
 \zeta B_{0,n}=\rho_n*(\zeta B(0))+
 \int\rho_n(s-y)(\zeta(s)-\zeta(y))B(0,y)\,dy.
\]
The first term is bounded in $C^\alpha$ by the initial localized norm. The second is bounded in $W^{1,\infty}$ by $C_\zeta\|B(0)\|_\infty$, since the kernels of a rescaled smooth mollifier satisfy $\int |v|\,|\rho_n'(v)|\,dv\le C$. Choose the initial primitives with the original initial point. Proposition~\ref{prop:positive-critical-stability} gives smooth Lagrangian trajectories on $[0,T]$ for all sufficiently large $n$, with $B_n\to B$ in $C([0,T];X_p)$. This convergence gives common bounds for their $X_p$ norms and parametrization speeds. It also gives a common positive chord--arc lower bound, since the change in each chord is bounded by $\|B_n-B\|_\infty$ times the parameter distance.

All constants in \eqref{eq:local-holder-field} can therefore be fixed before applying Gronwall to the smooth trajectories. This gives uniform bounds for $\zeta B_n$ and $\zeta\partial_t B_n$ in $C^\alpha$. Passing to the uniform limit, using the defining H\"older difference quotients, gives boundedness of $\zeta B$ in $C^\alpha$ and Lipschitz continuity in time with values in that space.

We can now apply \eqref{eq:local-holder-field} to the limiting trajectory. Integrating the contour equation at each fixed parameter value and taking the supremum and H\"older difference quotients yields the integral inequality for $1+\|\zeta B(t)\|_{C^\alpha}$. Gronwall gives \eqref{eq:local-holder-bound} with the actual initial localized norm.

For the geometric conclusion, use normalized arclength at time zero. Even if the original label is rough on the regular arc, this change is valid on the entire interval. To see this, fix $\psi=\phi(0,\cdot)^{-1}$ from \eqref{eq:positive-arc-map}. Then
\[
 \psi'=\frac{L(0)}{2\pi}\bigl(|B(0,\cdot)|^{-1}\circ\psi\bigr)\in X_p,
 \qquad \partial_\xi z(t,\psi(\xi))=(B(t)\circ\psi)(\xi)\,\psi'(\xi).
\]
Composition and multiplication preserve the $C^1$ dependence on time in $X_p$ because $\psi$ is fixed. The relabeled contour solves the same contour equation by change of variables. On any compact subarc of the initial regular region we can now take a cutoff equal to one there with localized initial derivative in $C^\alpha$. The estimate and the positive lower bound on $|B|$ give local $C^{1,\alpha}$ regularity on the transported subarc.
\end{proof}

\subsection{Persistence of non-Dini tangents}\label{subsec:persistent-nondini}
The preceding results propagate local H\"older regularity on arcs away from an exceptional point. We now study the increments at the exceptional point itself. The idea is to approximate the initial nested profile by finite sums, use the stability estimate for the discarded tail, and control the evolution of each smooth approximation in a slightly stronger Besov norm.

\begin{corollary}[Persistence of the logarithmic tangent modulus]\label{cor:persistent-nondini}
Fix $1<p<\infty$ and a curve from Proposition~\ref{prop:critical-nondini} with a sufficiently small nonzero perturbation amplitude. Let $P(t)$ be the trajectory of the accumulation point of the bumps under the flow of Theorem~\ref{thm:critical-local}. For some $ t_{\mathrm D},r_*>0$ and $0<c_*\le C_*<\infty$, the unit tangent $\tau(t)$ in normalized arclength satisfies
\begin{equation}\label{eq:persistent-nondini-modulus}
 \frac{c_*}{\log(e/r)}\le\omega_{\tau(t)}(r)\le\frac{C_*}{\log(e/r)},
 \qquad 0<r\le r_*,\quad 0\le t\le t_{\mathrm D}.
\end{equation}
More precisely, if $\xi_P(t)$ is the normalized arclength coordinate of $P(t)$, then, possibly adjusting $c_*,C_*,r_*$,
\[
 \frac{c_*}{\log(e/|h|)}\le |\tau(t,\xi_P(t)+h)-\tau(t,\xi_P(t))|
 \le \frac{C_*}{\log(e/|h|)},\qquad 0<|h|\le r_*,\quad 0\le t\le t_{\mathrm D}.
\]
In particular, for either sign,
\[
 \int_0^{r_*}\frac{|\tau(t,\xi_P(t)\pm h)-\tau(t,\xi_P(t))|}{h}\,dh=\infty,
 \qquad 0\le t\le t_{\mathrm D}.
\]
The transported arcs away from the accumulation point retain their local $C^{1,\alpha}$ regularity for each $0<\alpha<1$.
\end{corollary}
\begin{proof}
Keep the smooth parameter of the reference curve as a Lagrangian parameter, with $s=0$ at the accumulation point. In this parametrization the initial graph abscissa is a fixed smooth local coordinate. Let $B^0$ be the derivative of the perturbed curve. Truncate the profile at level $n$ by setting
\[
 v^{(n)}(s)=\sum_{j=2}^{n} j^{-2}\vartheta(2^j s).
\]
Subtract $v^{(n)}(0)$ and recompute the scalar $d$ to keep the primitive compactly supported. Write $B^{(n),0}$ for the derivative of the resulting smooth closed curve. For all sufficiently large $n$ its primitive is a regular positively oriented embedding. Fix $1/p<\theta<1$, put $\beta=\theta-1/p$. The scaling estimate in the proof of Proposition~\ref{prop:critical-nondini} gives
\begin{equation}\label{eq:nondini-approx-initial}
 \|B^{(n),0}-B^0\|_{X_p}\le C/n,
 \qquad 1+\|B^{(n),0}\|_{X_p^\theta}\le C2^{\beta n}.
\end{equation}
The tail $\sum_{j>n}j^{-2}$ controls the critical error, including the errors in $v^{(n)}(0)$ and in the compensating scalar. The higher norm is bounded by $C(1+\sum_{j\le n}j^{-2}2^{\beta j})$. The fixed cutoffs and changes of coordinates act boundedly in both spaces. Integration of the slope perturbations gives convergence of the initial marked points.

Fix a compact interval $[0,S]$ of critical existence with $S>0$. By Proposition~\ref{prop:positive-critical-stability}, all sufficiently large $n$ give Lagrangian trajectories $B^{(n)}$ on this interval, with a common positive chord--arc lower bound and uniform bounds on the parametrization speed and critical norm, and
\begin{equation}\label{eq:nondini-approx-evolution}
 \sup_{t\le S}\|B^{(n)}(t)-B(t)\|_{X_p}\le C_S/n.
\end{equation}
The higher-norm estimate \eqref{eq:cauchy-higher-tame} and Gronwall give
\begin{equation}\label{eq:nondini-approx-higher}
 \sup_{t\le S}(1+\|B^{(n)}(t)\|_{X_p^\theta})\le C_S2^{\beta n}.
\end{equation}
The local $X_p^\theta$ solution agrees with the critical solution by uniqueness. The common geometry and \eqref{eq:nondini-approx-higher} allow it to continue throughout $[0,S]$, as in Appendix~\ref{app:spectral-tails}. The constant $C_S$ is independent of $n$.

Let $\mathcal N(b)=b/|b|$ for $b\ne0$, and define the unit tangent as a function of the Lagrangian parameter and its time derivative by
\[
 U=\mathcal N(B),\qquad U_t=\mathcal G(B),\qquad
 \mathcal G(B)=D\mathcal N(B)\mathcal F_0(B),
\]
where the differential of $\mathcal N$ is real linear. The map $\mathcal N$ and its differential have smooth extensions from the annulus determined by the common bounds on $|B|$. The critical product and composition estimates and \eqref{eq:cauchy-physical-lip} show that both $\mathcal N$ and $\mathcal G$ are Lipschitz in $X_p$ on the bounded nondegenerate sets of derivatives under consideration. Also, by the tame product and composition bounds and \eqref{eq:cauchy-higher-tame},
\[
 \|\mathcal N(B)\|_{X_p^\theta}+\|\mathcal G(B)\|_{X_p^\theta}
 \le C(1+\|B\|_{X_p^\theta})
\]
on these sets for $B\in X_p^\theta$. In the product defining $\mathcal G$, the lower bound on $|B|$ controls $\|D\mathcal N(B)\|_\infty$ and the critical estimate controls $\|\mathcal F_0(B)\|_\infty$. This explains the linear dependence on the higher norm.

Use the embeddings $X_p\hookrightarrow C^0$ and $X_p^\theta\hookrightarrow C^\beta$, with $0<\beta<1$. Equations \eqref{eq:nondini-approx-evolution} and \eqref{eq:nondini-approx-higher} imply, for $H=\mathcal N$ or $H=\mathcal G$ and $d(s,s')\le D2^{-m}$ with any fixed $D>0$,
\begin{align*}
 |H(B(t))(s)-H(B(t))(s')|
 &\le 2\|H(B(t))-H(B^{(n)}(t))\|_\infty\\
 &\quad+[H(B^{(n)}(t))]_{C^\beta}d(s,s')^\beta\\
 &\le C_{S,D}\bigl(n^{-1}+2^{-\beta(m-n)}\bigr).
\end{align*}
Taking $n=\lfloor m/2\rfloor$ yields
\begin{equation}\label{eq:nondini-rate}
 \sup_{t\le S}\bigl(\omega_{U(t)}(D2^{-m})+\omega_{U_t(t)}(D2^{-m})\bigr)
 \le C_{S,D}/m
\end{equation}
for all sufficiently large $m$ in the fixed Lagrangian coordinate. The estimate for $U_t$ is the key to retaining a lower bound for the increments of $U$.

Let $x$ be the graph abscissa, measured in the fixed scale of the bump profile, and let $s(x)$ be its initial label, with $s(0)=0$. Whenever $2^{-m-1}\le |x|\le 2^{-m}$, the terms with $j\ge m+2$ vanish at $x$. Since $0\le\vartheta\le1$ and $\vartheta(0)=1$,
\[
 v(0)-v(x)\ge\sum_{j\ge m+2}j^{-2}\ge\frac1{m+2}.
\]
For large $m$ the cutoff is one throughout the dyadic interval and the correction term vanishes there. The variation of the smooth reference slope is $O(2^{-m})$. The map from slope to oriented unit tangent is bi-Lipschitz on the bounded slope range. Thus, for the fixed nonzero amplitude, there are $a>0$, $D<\infty$ and $m_0$ such that throughout every dyadic interval $m\ge m_0$,
\[
 |U(0,s(x))-U(0,0)|\ge a/m,\qquad d(s(x),0)\le D2^{-m}.
\]
Keep these labels fixed in time. Integration of $U_t$ and \eqref{eq:nondini-rate} give
\[
 |U(t,s(x))-U(t,0)|\ge (a-C_{S,D}t)/m .
\]
We may take $a$ proportional to the absolute amplitude $|\varepsilon|$, allowing $m_0$ to depend on $\varepsilon$. The chart fixes $D$, and $C_{S,D}$ is independent of $m$ and $n$. Thus $ t_{\mathrm D}=\min\{S,a/[2(1+C_{S,D})]\}$ works on every dyadic interval with $m\ge m_0$ on both sides of the point.

The map $x\mapsto\phi(t,s(x))$ is uniformly bi-Lipschitz near the accumulation point on $[0,S]$, by \eqref{eq:positive-arc-map} and the bounds on the parametrization speed. Every sufficiently small signed intrinsic increment $h$ therefore corresponds to an $x$ with $|x|\asymp|h|$ and $m\asymp\log(e/|h|)$. This proves the asserted pointwise lower bound. The upper bound for the full intrinsic modulus follows from \eqref{eq:nondini-rate} and the inverse Lipschitz bound, and the pointwise lower bound implies \eqref{eq:persistent-nondini-modulus}. In particular, for each sign and $0<\delta<r_*$,
\[
 \int_\delta^{r_*}\frac{|\tau(t,\xi_P(t)\pm h)-\tau(t,\xi_P(t))|}{h}\,dh
 \asymp \log\!\left(\frac{\log(e/\delta)}{\log(e/r_*)}\right),
 \qquad 0\le t\le t_{\mathrm D} .
\]
Corollary~\ref{cor:local-holder} applies on each complementary transported arc.
\end{proof}

\begin{remark}
The upper bound holds on every compact interval of critical existence, with a constant depending on the interval. The lower bound proved here is local in time and uses the nested structure of the data. For more general nested profiles we can choose a common time for all sufficiently small amplitudes by keeping track of the amplitude in the approximation error.
\end{remark}

\begin{corollary}[Persistence of Dini divergence for nested profiles]\label{cor:persistent-tails}
Let $a_j\ge0$, $\sum_{j\ge2}a_j<\infty$, and $R_m=\sum_{j>m}a_j$. Fix a smooth reference boundary, a graph chart and the cutoffs in Proposition~\ref{prop:critical-nondini}. Use $a_j$ instead of $j^{-2}$ in that construction, with amplitude $\varepsilon>0$. Fix $1<p<\infty$.

There exist $\varepsilon_0, t_{\mathrm D},r_*,c,C>0$, $C_0<\infty$ and an integer $m_b$, independent of $0<\varepsilon\le\varepsilon_0$, such that the corresponding critical solutions exist on $[0, t_{\mathrm D}]$. Write $\tau_\varepsilon$ for the intrinsic unit tangent and $\xi_{P,\varepsilon}(t)$ for the arclength coordinate of the transported accumulation point. With $S_M=\sum_{m=m_b}^M R_m$, for each sign, all sufficiently large $M$, and $0\le t\le t_{\mathrm D}$,
\begin{equation}\label{eq:nested-integrated-tails}
\begin{split}
 c\varepsilon S_M-C_0&\le \int_{2^{-M-1}}^{r_*}
 \frac{|\tau_\varepsilon(t,\xi_{P,\varepsilon}(t)\pm h)-\tau_\varepsilon(t,\xi_{P,\varepsilon}(t))|}{h}\,dh\\
 &\le C\varepsilon S_M+C_0.
\end{split}
\end{equation}
In particular, for every fixed positive amplitude in this range, both one-sided absolute Dini integrals diverge throughout $[0, t_{\mathrm D}]$ if and only if $\sum_j j a_j=\infty$.

If, in addition, $R_m>0$ and $R_{\lfloor m/2\rfloor}\le C_RR_m$ for all sufficiently large $m$, the interval can be shortened, independently of $\varepsilon$, so that
\begin{equation}\label{eq:nested-pointwise-tails}
\begin{split}
 c\varepsilon R_m&\le |\tau_\varepsilon(t,\xi_{P,\varepsilon}(t)+h)-\tau_\varepsilon(t,\xi_{P,\varepsilon}(t))|\le C\varepsilon R_m,\\
 c\varepsilon R_m&\le \omega_{\tau_\varepsilon(t)}(2^{-m})\le C\varepsilon R_m
\end{split}
\end{equation}
for $2^{-m-1}\le |h|\le2^{-m}$, $0\le t\le t_{\mathrm D}$ and $m\ge m_0(\varepsilon)$. The constants may depend on the fixed profile, chart, reference and $p$. Only the threshold $m_0$ may also depend on the amplitude. In particular, $a_j=j^{-1-\nu}$, $0<\nu\le1$, yields a persistent modulus comparable to $\varepsilon[\log(e/r)]^{-\nu}$ at sufficiently small scales. The transported arcs away from the accumulation point retain their local $C^{1,\alpha}$ regularity for $0<\alpha<1$.
\end{corollary}
\begin{proof}
\emph{Uniform estimates for the approximating curves.} The summability of $a_j$ places the nested profile in every $X_p$ by the scaling estimate in Proposition~\ref{prop:critical-nondini}. Work in the fixed smooth parameter of the reference. The graph perturbation, its subtracted constant and its correction term are linear in $\varepsilon$. If $B_\varepsilon^0$ is the full initial derivative and $B_{\varepsilon,n}^0$ is the derivative obtained by retaining the terms through index $n$, then, for $1/p<\theta<1$ and $\beta=\theta-1/p$,
\[
 \|B_{\varepsilon,n}^0-B_\varepsilon^0\|_{X_p}\le C\varepsilon R_n,
 \qquad 1+\|B_{\varepsilon,n}^0\|_{X_p^\theta}\le C2^{\beta n}.
\]
The second inequality follows from $\sum_{j\le n}a_j2^{\beta j}\le2^{\beta n}\sum_j a_j$. All these data, including their initial positions, differ from the smooth reference by $O(\varepsilon)$ in the phase space $\mathcal E_p$, uniformly in $n$. Choose a compact time interval $[0,S]$ with $S>0$ of the reference solution and reduce $\varepsilon_0$ using Proposition~\ref{prop:positive-critical-stability}. The full and truncated solutions then have common bounds on the chord--arc constant, parametrization speed and critical norm on $[0,S]$. Applying the Lipschitz estimate for the contour vector field to the two solutions and integrating gives
\[
 \sup_{t\le S}\|B_{\varepsilon,n}(t)-B_\varepsilon(t)\|_{X_p}\le C_S\varepsilon R_n.
\]
The higher-norm estimate \eqref{eq:cauchy-higher-tame} gives $1+\|B_{\varepsilon,n}(t)\|_{X_p^\theta}\le C_S2^{\beta n}$ on the same interval. Both constants are independent of $n$ and $\varepsilon$. Comparing the two trajectories directly is what preserves the factor $\varepsilon R_n$.

Apply the estimates for $\mathcal N$ and $\mathcal G$ in the proof of Corollary~\ref{cor:persistent-nondini} to these trajectories. The embeddings into $C^0$ and $C^\beta$, followed by the choice $n=\lfloor m/2\rfloor$, give, for each fixed $D>0$,
\begin{equation}\label{eq:nested-general-modulus}
 \sup_{t\le S}\bigl(\omega_{U_\varepsilon(t)}(D2^{-m})+
 \omega_{\partial_t U_\varepsilon(t)}(D2^{-m})\bigr)
 \le C_{S,D}\bigl(\varepsilon R_{\lfloor m/2\rfloor}+2^{-\beta m/2}\bigr).
\end{equation}
These estimates use the fixed Lagrangian parameter. The two tails $R_{\lfloor m/2\rfloor}$ and $R_{m+1}$ need not be comparable at an individual scale. For the Dini integral, however, only their sums over scales matter. This is why the integrated result does not require the additional tail condition in the pointwise statement.

\emph{Summing the increments.} Fix either side of the initial accumulation point and let $x>0$ denote the absolute initial graph abscissa in the fixed scale of the profile. Write $D_t(x)$ for the magnitude of the increment of $U_\varepsilon(t)$ between the corresponding Lagrangian parameter and the parameter of the accumulation point. The smooth change from the graph abscissa to the Lagrangian parameter gives a fixed $D$ such that the two parameter values have distance at most $D2^{-m}$ for $x\in I_m=[2^{-m-1},2^{-m}]$. Choose $m_b$ large enough for \eqref{eq:nested-general-modulus} and so that these intervals lie where the cutoff is one and the correction term vanishes. The bumps with $j\ge m+2$ vanish at $\pm x$, while all other contributions to $v(0)-v(\pm x)$ are nonnegative. The smooth reference slope differs from its value at zero by $O(2^{-m})$. The slope-to-unit-tangent map is bi-Lipschitz on the common bounded slope range. Thus, for $x\in I_m$,
\[
 D_0(x)\ge c_1\varepsilon R_{m+1}-C2^{-m}.
\]
Integrating the difference of the two time derivatives at fixed Lagrangian parameters and using \eqref{eq:nested-general-modulus} gives
\begin{align*}
 |D_t(x)-D_0(x)|&\le C t(\varepsilon R_{\lfloor m/2\rfloor}+2^{-\beta m/2}),\\
 D_t(x)&\le C(\varepsilon R_{\lfloor m/2\rfloor}+2^{-\beta m/2}).
\end{align*}
Here and below the constants are common to both signs. The sums needed for integration over the intervals $I_m$ satisfy
\[
 \sum_{m=m_b}^M R_{m+1}\ge S_M-R_{m_b},\qquad
 \sum_{m=m_b}^M R_{\lfloor m/2\rfloor}\le 2S_M+2\sum_{k=\lfloor m_b/2\rfloor}^{m_b-1}R_k.
\]
The second estimate holds because each index occurs at most twice. The geometric error terms $2^{-m}$ and $2^{-\beta m/2}$ are summable. Integration with $dx/x$ on each $I_m$ therefore gives
\[
 (\log 2)\varepsilon(c_1-2Ct)S_M-C'\le
 \int_{2^{-M-1}}^{2^{-m_b}}D_t(x)\,\frac{dx}{x}
 \le C'\varepsilon S_M+C'.
\]
Choose $0< t_{\mathrm D}\le S$ so that $2C t_{\mathrm D}\le c_1/2$. This choice is independent of $\varepsilon$.

For the passage to intrinsic increments, let $h=h_t(x)>0$ be the absolute distance in normalized arclength from the transported point on the chosen side. On a common chart, $h_t(x)/x$ and $h_t'(x)$ have uniform positive lower and finite upper bounds. Hence $dh/h$ and $dx/x$ are comparable. The integral of the nonnegative function $D_t$ is comparable in the two coordinates. Choose a fixed $r_*>0$ within the image of the common chart on both sides. Adjusting the integration endpoints to $2^{-M-1}$ and $r_*$ changes the integral by at most a constant independent of $M,t,\varepsilon$, since the endpoints change by bounded factors and $D_t\le2$. This proves \eqref{eq:nested-integrated-tails}. Finally, $\sum_{m\ge m_b} R_m=\sum_{j>m_b}(j-m_b)a_j$, giving the equivalence in the statement. In the summable case, \eqref{eq:nested-general-modulus} also gives a summable dyadic bound for the full modulus in the Lagrangian parameter. The uniformly bi-Lipschitz arclength change transfers this bound to the intrinsic modulus, so the latter is Dini on $[0,S]$.

\emph{Pointwise estimates for comparable tails.} Suppose now that the additional tail condition holds. For large $m$,
\[
 R_m\le R_{\lfloor(m+1)/2\rfloor}\le C_R R_{m+1}.
\]
Iterating $R_m\ge C_R^{-1}R_{\lfloor m/2\rfloor}$ down to a fixed range of indices takes at most $1+\log_2 m$ steps. Positivity on that range gives $R_m\ge c m^{-\kappa}$ for some $\kappa>0$. For each $\varepsilon>0$ we can therefore choose $m_0(\varepsilon)$ so large that $2^{-\beta m/2}+2^{-m}$ is smaller than any prescribed positive multiple of $\varepsilon R_m$ for all $m\ge m_0(\varepsilon)$. The initial estimate then gives $D_0(x)\ge c_2\varepsilon R_m$ with $c_2>0$ independent of $\varepsilon$. Equation \eqref{eq:nested-general-modulus} bounds the error $|D_t-D_0|$ by $C_2t\varepsilon R_m$ and the full modulus of $U_\varepsilon$ by $C_2\varepsilon R_m$. Reducing $ t_{\mathrm D}$ further to ensure $C_2 t_{\mathrm D}\le c_2/2$ proves the two-sided pointwise bound in the fixed Lagrangian chart. The bi-Lipschitz arclength change shifts the dyadic index by at most a fixed number of integers. The adjacent-tail inequality preserves comparability under these shifts, giving \eqref{eq:nested-pointwise-tails}, including the upper bound for the full intrinsic modulus. Its lower bound follows by taking a single increment of size $2^{-m}$. Corollary~\ref{cor:local-holder} applies on the complementary arcs.
\end{proof}

\begin{remark}[A lacunary profile]
The integrated conclusion applies even when the ratios $R_{\lfloor m/2\rfloor}/R_m$ are unbounded. For instance, take $n_k=2^{2^k}$, $a_{n_k}=1/n_k$ and all other coefficients zero. Then $\sum a_j<\infty$ and $\sum j a_j=\infty$, while $R_{n_k}\asymp n_k^{-2}$. The increment between $2^{-n_k}$ and $2^{1-n_k}$ detects $a_{n_k}=n_k^{-1}$, much larger than $R_{n_k}$. The other nonzero bumps take the same values at these two points. On the initial perturbed curve the smooth reference contributes only $O(2^{-n_k})$. Their distance in normalized arclength is at most $D2^{-n_k}$ for fixed $D$. Subdividing the arc into a bounded number of pieces shows that $\omega_{\tau(0)}(2^{-n_k})\gtrsim\varepsilon n_k^{-1}$ for large $k$. Thus the pointwise upper bound by a constant times $R_m$ need not hold for arbitrary summable coefficients, even initially. The integral estimate \eqref{eq:nested-integrated-tails} is the appropriate conclusion in this case.
\end{remark}

\section{Intrinsic critical control and continuation}\label{sec:intrinsic-main}
The local construction of Section~\ref{sec:critical-material} uses a positive chord--arc lower bound. In this section we remove that bound from the lifespan estimate. We first control the Cauchy operator by the number of graph arcs needed to cover the boundary, then estimate this number in terms of the intrinsic tangent norm. Finally, the equation in normalized arclength gives a closed estimate for the evolution of that norm.
\subsection{Cauchy integrals between graph arcs}\label{subsec:graph-count-proof}
\begin{proposition}[Cauchy bound for a graph partition]\label{prop:graph-count-cauchy}
Let $\Gamma$ be a regular $C^1$ Jordan curve partitioned into $N$ arcs which, after rigid motions, are graphs with Lipschitz constants at most $M_g$. In normalized arclength, for $1<r<\infty$,
\begin{equation}\label{eq:graph-count-cauchy}
 \|\mathscr C_\gamma f\|_{L^r}\le C_{r,M_g}(1+\mathfrak A(\Gamma))^{1/r}N^{1-1/r}\|f\|_{L^r}\le C_{r,M_g}N\|f\|_{L^r}.
\end{equation}
With $L^r$ measured in arclength (or, equivalently, normalized arclength with the same constant on both sides), the same estimate holds for the spatial maximal truncation
\[
 \mathscr C_\Gamma^* f(w)=\sup_{\epsilon>0}
 \left|\int_{\Gamma\cap\{|w-\eta|>\epsilon\}}
             \frac{f(\eta)}{w-\eta}\,d\eta\right|,\qquad w\in\Gamma,
\]
where $d\eta$ is the oriented complex differential and $f$ is identified with its density on the curve. The constants are independent of the lengths of the arcs and their mutual distances.
\end{proposition}
\begin{proof}
Each arc has length at most $2(1+M_g^2)^{1/2}R$ in a disk of radius $R$. Thus $\mathfrak A(\Gamma)\le2(1+M_g^2)^{1/2}N$. After a dilation, the normalized arclength parametrization has unit speed. Extend the $i$th graph by constants equal to its endpoint heights, and extend its density $f_i$ by zero, keeping the orientation. The full graph $\Sigma_i$ has the same slope bound and $\|f_i\|_{L^r(\Sigma_i)}$ is unchanged. We give the graph case of David's transfer argument \cite[Proposition~5, (16), p.~164]{David1984} to track the dependence on $\mathfrak A(\Gamma)$ and $N$. We estimate the Cauchy integral with density supported on one graph at points of the whole contour, without a lower bound on their distance to that graph.

In coordinates adapted to the source graph write $\Sigma_i=\{(v,b(v)):v\in\mathbb R\}$. Write $H_{i,\epsilon}(w)=\int_{\Sigma_i\cap\{|w-\eta|>\epsilon\}}f_i(\eta)/(w-\eta)\,d\eta$ for its spatially truncated integral and $H_{i,0}(w)$ for the full integral off the graph. For $q=(v,b(v))$ use the pair of open cones
\[
 \mathcal C(q)=\{(x,y): |x-v|<\eta_0|y-b(v)|\},\qquad \eta_0=\frac1{2(1+M_g)}.
\]
For $w=(x,y)\in\mathcal C(q)$ set $a=|w-q|$. Since
\[
 \operatorname{dist}(w,\Sigma_i)\ge\frac{|y-b(x)|}{\sqrt{1+M_g^2}}
 \ge \frac{(1-M_g\eta_0)|y-b(v)|}{\sqrt{1+M_g^2}},
\]
we have $\operatorname{dist}(w,\Sigma_i)\asymp_{M_g}a$. Let $M_i$ denote the arclength Hardy--Littlewood maximal operator on $\Sigma_i$ (averages over graph intersections with disks centered at the evaluation point), and $C_i^* f_i(q)=\sup_{\epsilon>0}|H_{i,\epsilon}(q)|$ the spatial maximal Cauchy truncation there. We claim that
\[
 \sup_{\epsilon>0}|H_{i,\epsilon}(w)|
 \le C_{M_g}\bigl(C_i^* f_i(q)+M_i(|f_i|)(q)\bigr).
\]
Compare $H_{i,0}(w)$ with the truncation at $q$ of radius $2a$. On $B(q,2a)$ the absolute integral at $w$ is bounded by $C M_i(|f_i|)(q)$. Outside that disk the kernel difference is at most $C a/|\eta-q|^2$, which sums to the same bound on dyadic annuli.

If $\epsilon\le2a$, the difference between $H_{i,0}$ and $H_{i,\epsilon}$ is bounded by $C a^{-1}\int_{B(q,3a)}|f_i|\,d\sigma_i$, where $\sigma_i$ is graph arclength.

If $\epsilon>2a$, compare instead the two truncations of radius $\epsilon$, centered at $w$ and $q$. On the symmetric difference their retained kernels are bounded by $1/\epsilon$ and $|\eta-q|\le\epsilon+a$. On the common exterior the kernel difference sums to at most $C(a/\epsilon)M_i(|f_i|)(q)$. All constants are uniform in $a$ and $\epsilon$.

Thus the graph estimates for $C_i^*$ and $M_i$ \cite{CMM1982,David1984} give
\[
 \|N_i\|_{L^r(\Sigma_i)}\le C_{r,M_g}\|f_i\|_{L^r(\Sigma_i)},\qquad
 N_i(q)=\sup_{w\in\mathcal C(q)}G_i(w),\quad G_i(w)=\sup_{\epsilon>0}|H_{i,\epsilon}(w)|.
\]
For measurability of $G_i$ one may take positive rational radii decreasing to each prescribed radius.

We transfer the maximal estimate on the graph to the contour by comparing their level sets. For $h>0$, set $E_h=\{v\in\mathbb R:N_i((v,b(v)))>h\}$. The strict cone inequalities make $E_h$ open, and the preceding estimate gives it finite length. If $w=(x,y)\notin\Sigma_i$ and $d=|y-b(x)|$, every $v$ with $|v-x|<c_0d$, $c_0=\eta_0/2$, satisfies $w\in\mathcal C((v,b(v)))$. This follows from $|y-b(v)|\ge d-M_g|v-x|\ge d/2$.

If in addition $G_i(w)>h$, $(x-c_0d,x+c_0d)$ lies in a single component $J$ of $E_h$. Thus $x\in J$, $d\le |J|/(2c_0)$, and $w$ lies in a disk of radius $C|J|$ centered on the graph above the midpoint of $J$. Taking $\sigma=\mathcal H^1\lfloor_\Gamma$, we obtain
\[
 \sigma\{w\in\Gamma\setminus\Sigma_i:G_i(w)>h\}
 \le C\mathfrak A(\Gamma)\sum_J |J|=C\mathfrak A(\Gamma)|E_h|.
\]
Integrating against $rh^{r-1}\,dh$ and using $dv\le d\sigma_i$ yields
\[
 \|G_i\|_{L^r(\Gamma\setminus\Sigma_i,d\sigma)}
 \le C_{r,M_g}\mathfrak A(\Gamma)^{1/r}\|f_i\|_{L^r(\Sigma_i)}.
\]
On $\Gamma\cap\Sigma_i$ we can use $C_i^*$ directly, since $\sigma\lfloor_{\Sigma_i}\le\mathcal H^1\lfloor_{\Sigma_i}$. This includes any portion of the contour that lies on the extension of the graph.

Sum the maximal bounds over the arcs. By H\"older's inequality,
\[
 \sum_i\|f_i\|_{L^r(\Sigma_i)}
 \le N^{1-1/r}\Big(\sum_i\|f_i\|_{L^r(\Sigma_i)}^r\Big)^{1/r}
 =N^{1-1/r}\|f\|_{L^r(\Gamma)}.
\]
This proves the maximal estimate. For smooth densities the principal values defined by spatial and parameter truncations agree by Lemma~\ref{lem:physical-cauchy-dependence}. Density gives \eqref{eq:graph-count-cauchy}.
\end{proof}

\subsection{Intrinsic gradient bounds}

We now estimate the gradient of the velocity from the intrinsic quantities in \eqref{eq:intrinsic-ahlfors}. The patch is always the bounded domain enclosed by the positively oriented curve, with vorticity one. For related estimates of the Beurling transform of a domain indicator in terms of its boundary normal, see Cruz and Tolsa \cite{CruzTolsa2012}. Cantero, Mateu, Orobitg and Verdera \cite{CMOV2023} treat the persistence of H\"older boundary regularity for a wider class of odd homogeneous kernels. We write $\gamma_\xi=\ell \tau$ with $\ell=\mathcal H^1(\Gamma)/(2\pi)$.

\begin{proposition}[Intrinsic critical control of the ambient velocity]\label{prop:intrinsic-critical-gradient}
Let $1<p<\infty$ and let $\Gamma$ be a positively oriented regular $C^1$ Jordan curve whose unit tangent in normalized arclength satisfies $\tau\in X_p$. There is a finite, nondecreasing function $D_p$ of the regular-curve constant such that the Euler velocity of its patch of vorticity one satisfies
\begin{equation}\label{eq:intrinsic-gradient}
 \|Du\|_{L^\infty(\RR^2)}\le D_p(\mathfrak A(\Gamma))(1+\mathcal K_p(\Gamma)),\qquad
 \mathfrak A(\Gamma)\le C_p(1+\mathcal K_p(\Gamma)^p).
\end{equation}
In addition, the graph-partition bound gives
\begin{equation}\label{eq:explicit-intrinsic-lambda}
 \|Du\|_\infty\le C_p(1+\mathcal K_p(\Gamma))^{p+1}.
\end{equation}
Here $D_p$ is a finite nondecreasing majorant for the regular-curve operator constants, enlarged to absorb constants depending only on $p$. We need no estimate on its growth, since \eqref{eq:explicit-intrinsic-lambda} follows directly from Proposition~\ref{prop:graph-count-cauchy}.
\end{proposition}
\begin{proof}
\emph{Variation and graph partition.} The critical Besov norm controls the $p$-variation on a period. This is the periodic form of Peetre's variation embedding (see \cite[Theorem~5]{BourdaudLanzaSickel2006}). We give the short proof to track the number of graph arcs. For a continuous function $f$ let
\[
 V_p(f)=\sup_{0=s_0<\cdots<s_n=2\pi}\left(\sum_{i=1}^n|f(s_i)-f(s_{i-1})|^p\right)^{1/p}.
\]
We claim that
\begin{equation}\label{eq:intrinsic-pvariation}
 V_p(f)\le C_p\|f\|_{X_p}.
\end{equation}
For a trigonometric polynomial $P$ of frequency support $|n|\le C_0 \Lambda$, $\Lambda\ge1$, split any partition into intervals of length at most $\Lambda^{-1}$ and the longer intervals. For the former, H\"older's inequality and Bernstein's inequality give
\[
 \sum_{|I|\le \Lambda^{-1}} |P(b_I)-P(a_I)|^p
 \le \Lambda^{1-p}\|P'\|_p^p\le C \Lambda\|P\|_p^p.
\]
For the longer intervals the sets of left endpoints and of right endpoints are separately $\Lambda^{-1}$-separated on the lifted period (with bounded overlap after periodization). On an interval $J_x$ of radius $(4\Lambda)^{-1}$ about an endpoint $x$, average $|P(x)|\le |P(v)|+\int_{J_x}|P'|$ over $v\in J_x$ and apply H\"older to each term. This gives
\[
 |P(x)|^p\le C_p\left(\Lambda\int_{J_x}|P|^p+\Lambda^{1-p}\int_{J_x}|P'|^p\right).
\]
Summing over these endpoints and using bounded overlap and Bernstein gives the same bound $C\Lambda\|P\|_p^p$ for the long-interval increments. Hence $V_p(P)\le C_p \Lambda^{1/p}\|P\|_p$. Apply this to each dyadic block, including the low block with $\Lambda=1$, use Minkowski's inequality for every partition and then sum the dyadic bounds. The dyadic partial sums converge uniformly by the critical embedding, so the estimate passes to every finite partition of $f$. This proves \eqref{eq:intrinsic-pvariation}.

To turn the variation bound into a geometric estimate, partition the curve into arcs on which the tangent stays close to a fixed direction. Starting at $0$ in normalized arclength, stop at the first subsequent label where $|\tau(\xi)-\tau(\xi_i)|=1/2$, or at the end of the period if no such label exists. Each completed interval contributes $2^{-p}$ to the sum defining $V_p(\tau)^p$. Thus the number of intervals is at most $1+2^pV_p(\tau)^p$ (if the last exit is the endpoint it is counted only once). Continuity and finiteness of the variation justify the construction. On each such interval $I_i$,
\[
 \tau(\xi)\cdot \tau(\xi_i)\ge 1-\tfrac12(1/2)^2=7/8.
\]
The projection onto $\tau(\xi_i)$ is strictly increasing along the arc, with derivative with respect to physical arclength at least $7/8$. Since the projection of a disk of radius $r$ is an interval of length $2r$, the length of this arc lying in the disk is at most $16r/7$. Summing over the finitely many arcs and using \eqref{eq:intrinsic-pvariation} proves the second estimate in \eqref{eq:intrinsic-gradient}. No separation of distinct arcs is required.

\smallskip\noindent\emph{Intrinsic Cauchy bounds.} Dilate the curve by $\ell^{-1}$ so that the normalized arclength parametrization has unit speed. This leaves the velocity gradient unchanged, since the velocity of a patch dilated by a factor $a>0$ satisfies $u_a(ax)=a u(x)$. David's theorem on regular curves \cite[Definition~1, Theorem~1 and its corollary]{David1984} bounds the $L^p$ operator norm in terms of $p$ and the upper Ahlfors constant alone.

The reduction to compact parameter intervals cited in Lemma~\ref{lem:physical-cauchy-dependence} applies directly. With $B=\tau$ the tangential derivative identity \eqref{eq:cauchy-tangential-derivative} gives the $W^{1,p}$ bound with the same type of dependence. Interpolation therefore gives, in this coordinate,
\begin{equation}\label{eq:intrinsic-cauchy}
 \|\mathscr C_\gamma f\|_{X_p}\le C_p(\mathfrak A(\Gamma))\|f\|_{X_p}.
\end{equation}
The passage to smooth curves in Lemma~\ref{lem:physical-cauchy-dependence} establishes the derivative identity for each fixed embedding. Once we have that identity, we can estimate its right-hand side using the $L^p$ operator norm on the curve itself. For a Lagrangian parametrization with $0<m_*\le |B|\le M$, comparison of measures in David's theorem followed by the same interpolation gives
\begin{equation}\label{eq:cauchy-density-speed}
 \|\mathscr C_z f\|_{B^\theta_{p,1}}
 \le C_{p,\theta}(\mathfrak A(\Gamma),m_*,M)\|f\|_{B^\theta_{p,1}},\qquad 0<\theta<1.
\end{equation}
In particular, the constant is uniform even for a family with no common positive chord--arc lower bound. By \eqref{eq:cauchy-euler-vector-field} and the Besov product and composition estimates, we also have
\begin{equation}\label{eq:intrinsic-material-size}
 \|\mathcal F_0(B)\|_{X_p}\le C_p(\mathfrak A(\Gamma),m_*,M)(1+\|B\|_{X_p})^2.
\end{equation}

\smallskip\noindent\emph{Boundary traces.} In the rescaled coordinates, $\gamma_\xi=\tau$. Put $g_\tau=\overline \tau/\tau=\overline \tau^2$ and $H_f(w)=\int \tau(\xi)f(\xi)/(w-\gamma(\xi))\,d\xi$ for $w\notin\Gamma$. The difference characterization gives $\|g_\tau\|_{X_p}\le C_p(1+\mathcal K_p)$ and $|g_\tau|=1$. We justify the two continuous traces $H_{g_\tau}^{\rm int}=\mathscr C_\gamma g_\tau-i\pi g_\tau$ and $H_{g_\tau}^{\rm ext}=\mathscr C_\gamma g_\tau+i\pi g_\tau$ as follows. For a smooth parameter density $f$, subtract its value at the boundary point and use the exact identity $H_1=-2\pi i$ in the interior and $H_1=0$ in the exterior. The cancelled remainder has a continuous boundary value equal to the integral in \eqref{eq:cauchy-cancelled-smooth}.

To include tangential approach, use a local $C^1$ graph around the limiting point. Subtract the value of $f$ at the graph point whose horizontal coordinate is that of $w$. In the local integral the quotient of the Lipschitz density difference by the distance to $w$ is bounded by a multiple of the Lipschitz constant, since horizontal distance is a lower bound for the denominator. The rest of the curve is separated for this fixed graph chart. Dominated convergence gives the boundary value of the remainder. The jump is exactly the jump of $H_1$ times the boundary density. Thus the two trace formulas hold for smooth densities on the fixed $C^1$ embedding, including approaches tangent to the curve.

Approximate $g_\tau$ by smooth densities in $X_p$. By \eqref{eq:intrinsic-cauchy} and the critical embedding their traces converge uniformly.

The maximum modulus principle on the two components, using decay at infinity in the exterior, makes the off-curve functions uniformly Cauchy on the closures of both components. Uniform density convergence identifies the off-curve limit as $H_{g_\tau}$. We obtain
\[
 \sup_{w\notin\Gamma}|H_{g_\tau}(w)|\le \pi+C_p(\mathfrak A(\Gamma))(1+\mathcal K_p).
\]
\smallskip\noindent\emph{The ambient gradient.}
For the counterclockwise orientation, Green's formula with the convention in \eqref{Euler} gives $u(w)=\int G(w-\gamma(\xi))\tau(\xi)\,d\xi$ in the unit-speed coordinate, on either side of the curve. Put $q=(w-\gamma(\xi))^{-1}$. Then $\partial_1G=-(q+\bar q)/(4\pi)$ and $\partial_2G=(q-\bar q)/(4\pi i)$. Since $\tau\bar q=\overline{\tau g_\tau q}$, differentiation off the curve gives
\[
 \partial_1u=-\tfrac1{4\pi}(H_1+\overline{H_{g_\tau}}),\qquad
 \partial_2u=\tfrac1{4\pi i}(H_1-\overline{H_{g_\tau}}).
\]
For example, in the unit disk $H_1=-2\pi i$ and $H_{g_\tau}=0$ in the interior, yielding $\partial_1u=i/2$ and $\partial_2u=-1/2$, as for $u(w)=iw/2$. Since $|H_1|\le2\pi$, these formulas bound the classical gradient off the curve in operator norm (up to an absolute constant).

The Biot--Savart velocity is continuous on the plane by the bounded-vorticity log-Lipschitz estimate. In each component of the complement of the curve it is smooth and has bounded classical derivatives, hence belongs locally up to the boundary to $W^{1,\infty}$ on that component. For the exterior use a large disk containing the support of a test function and the entire patch. The Sobolev traces on the $C^1$ boundary agree with the continuous velocity.

For every scalar test function $\eta\in C_c^\infty(\RR^2)$ and each velocity component $u_k$, the Gauss--Green formula on the two domains gives
\[
 -\int_{\RR^2}u_k\partial_j\eta
 =\int_{\Omega}(\partial_j u_k)\eta
  +\int_{\RR^2\setminus\overline\Omega}(\partial_j u_k)\eta,
\]
because the normals on the common boundary are opposite and the velocity traces coincide. Thus the piecewise classical derivatives give the global weak derivatives in $L^\infty$, with no boundary measure. Convolution on the plane gives $\operatorname{Lip}_x u\le\|Du\|_\infty$ for the continuous representative, and the converse follows from differentiability almost everywhere. This proves the first estimate of \eqref{eq:intrinsic-gradient}.

\noindent\emph{Explicit polynomial bound.} The partition into arcs with monotone projections constructed above has slope at most $\sqrt{1-(7/8)^2}/(7/8)$ and $N\le C_p(1+\mathcal K_p^p)$. Proposition~\ref{prop:graph-count-cauchy} bounds the $L^p$ Cauchy norm by $C_pN$. By \eqref{eq:cauchy-tangential-derivative} for a unit-speed parametrization and interpolation the same bound holds on $X_p$. Repeating the trace and gradient estimates with this constant gives $\lambda\le C_pN(1+\mathcal K_p)\le C_p(1+\mathcal K_p)^{p+1}$, as claimed. Thus a bound on $\mathfrak A$ gives a gradient estimate linear in $1+\mathcal K_p$. The polynomial estimate holds for every curve in the proposition.
\end{proof}

\subsection{Sharpness of the static gradient bound}
We now show that replacing the summability index $1$ by any $q>1$ does not give a uniform ambient Lipschitz bound, even for continuous tangents. The construction uses the odd logarithmic slope from the introduction. We first verify its Besov regularity and then evaluate the velocity gradient near the singular point.
\begin{lemma}[Differences of the odd logarithmic profile]\label{lem:odd-log-differences}
Take an even smooth cutoff $\chi$ supported in $(-r_0,r_0)$, $0<r_0<1/4$, equal to one near zero. Set
\[
 g_{\rm odd}(x)=\chi(x)\frac{\operatorname{sgn}x}{\log(e/|x|)}\quad (0<|x|<r_0),\qquad g_{\rm odd}=0\quad\text{otherwise}.
\]
For each $1<p<\infty$ and all sufficiently small $h>0$,
\begin{equation}\label{eq:odd-log-differences}
 c_p\frac{h^{1/p}}{\log(e/h)}\le\|g_{\rm odd}(\cdot+h)-g_{\rm odd}\|_{L^p}\le C_p\frac{h^{1/p}}{\log(e/h)}.
\end{equation}
Consequently, among the indices $1\le q\le\infty$, precisely those with $q>1$ give $g_{\rm odd}\in B^{1/p}_{p,q}$.
\end{lemma}
\begin{proof}
For the lower bound, restrict $x$ to $[-3h/4,-h/4]$, where the two values have opposite signs and both magnitudes are comparable to $1/\log(e/h)$. For the upper bound write $L_h=\log(e/h)$. On $|x|\le2h$ the difference is bounded by $C/L_h$. On $2h<|x|\le\sqrt h$ the mean-value theorem gives $C h/(|x|L_h^2)$, since $|g_{\rm odd}'(v)|\le C/(|v|\log^2(e/|v|))$ near zero. The integral of its $p$th power is bounded by $C_p h/L_h^{2p}$ because $p>1$. On $|x|>\sqrt h$ the derivative is bounded by $C/|x|$ on a fixed bounded set, giving $C_p h^{(p+1)/2}$ for the integral of the $p$th power. This is $O_p(h/L_h^p)$.

These estimates prove \eqref{eq:odd-log-differences}, also for the periodized profile in a fixed chart. The difference characterization of $B^{1/p}_{p,q}$ therefore gives membership precisely for $q>1$, including $q=\infty$.

\end{proof}

\begin{lemma}[Velocity gradient of an odd logarithmic slope]\label{lem:odd-log-gradient}
Suppose that a positively oriented regular $C^1$ Jordan curve is locally given, after an orientation-preserving rigid motion, by $x+ib(x)$, with positive horizontal orientation, $b(0)=0$ and
\[
 b'(x)=\varepsilon\frac{\operatorname{sgn}x}{\log(e/|x|)}+O(|x|),\qquad \varepsilon>0.
\]
Let $u$ be the velocity of the patch of unit vorticity enclosed by this curve. For some fixed $r_1>0$,
\[
 \partial_1u_2(i\delta)=\frac{\varepsilon}{\pi}\log\!\left(\frac{\log(e/\delta)}{\log(e/r_1)}\right)+O(1)
 \qquad(\delta\downarrow0).
\]
In particular $Du\notin L^\infty(\RR^2)$.
\end{lemma}
\begin{proof}
For any positively oriented $C^1$ Jordan boundary, Green's formula gives
\[
 u(w)=\int_{\partial\Omega}G(w-z)\,dz,\qquad w\notin\partial\Omega.
\]
If $w\in\Omega$, apply Green's formula after removing a small disk centered at $w$. The integral of $G(w-z)\,dz$ along the circle vanishes because $G$ is constant there, and the removed area integral of the Biot--Savart kernel tends to zero by local integrability. For exterior points Green's formula applies directly. Differentiation under the boundary integral is justified by the positive distance from $w$ to the curve. Take $w=i\delta$ with $\delta>0$ sufficiently small. In the graph chart $dz=(1+ib'(x))\,dx$. Direct differentiation of $G(w-z)$ gives, after separating a fixed smaller chart $|x|<r_1$,
\[
 \partial_1u_2(i\delta)
 =\frac1{2\pi}\int_{-r_1}^{r_1}
 \frac{x b'(x)}{x^2+(\delta-b(x))^2}\,dx+O(1).
\]
The complementary arc stays a positive distance from the origin, which gives the bounded remainder.

With $L_x=\log(e/|x|)$, integration of the slope gives $b(x)=O(\varepsilon |x|/L_x+x^2)$ near zero. For $\delta\le |x|\le r_1$ write the integrand as $(b'(x)/x)/(1+((\delta-b(x))/x)^2)$. Its difference from $\varepsilon/(|x|L_x)$ is bounded by an integrable $O(1)$ term plus
\[
 \frac{C\varepsilon}{|x|L_x}\left(\frac{\delta^2}{x^2}+\frac{1}{L_x^2}+x^2\right).
\]
The first term is integrable uniformly in $\delta$, since $\delta^2\int_\delta^{r_1}x^{-3}\,dx\le1/2$. The second is bounded by an integral of $dx/(xL_x^3)$ near zero, and the third is integrable there. Thus the remainder is bounded independently of $\delta$. Shrinking $r_1$ to have $|b'|\le1/2$, the contribution from $|x|<\delta$ is bounded as well, since $|\delta-b(x)|\ge\delta/2$. Consequently
\begin{equation}\label{eq:odd-log-gradient-asymptotic}
 \partial_1u_2(i\delta)=\frac{\varepsilon}{\pi}\log\!\left(\frac{\log(e/\delta)}{\log(e/r_1)}\right)+O(1),\qquad\delta\downarrow0.
\end{equation}
The points $i\delta$ are off the curve by the local graph property and separation of the remaining contour. The classical velocity derivative is continuous off the curve, so its essential supremum is infinite.

\end{proof}

\begin{proposition}[Failure of the ambient Lipschitz bound at weaker summability]\label{prop:static-summability}
Arbitrarily close in $C^1$ to any smooth regular positively oriented Jordan curve there is a regular $C^1$ Jordan curve $\Gamma$, smooth except at one point, with
\[
 \tau_\Gamma\in\bigcap_{1<p<\infty,\ 1<q\le\infty} B^{1/p}_{p,q},
 \qquad \tau_\Gamma\notin X_p\quad(1<p<\infty),
 \qquad Du\notin L^\infty(\RR^2),
\]
where $u$ is the velocity of the patch of vorticity one. Moreover, there are smooth regular Jordan curves converging to $\Gamma$ in $C^1$, whose intrinsic tangents converge in each $B^{1/p}_{p,q}$, $q>1$, and whose velocity gradient norms tend to infinity. The smooth approximations have a common positive chord--arc lower bound in normalized arclength and uniformly bounded upper Ahlfors constants.
\end{proposition}
\begin{proof}
Choose a symmetric smooth graph chart on the reference curve, with horizontal tangent at the origin and positive horizontal orientation. Take the odd profile $g_{\rm odd}$ from Lemma~\ref{lem:odd-log-differences}, with its cutoff supported in the chosen graph chart. This is a continuous odd function, smooth off zero, with integral zero. Thus its primitive $P_{\rm odd}(x)=\int_{-\infty}^x g_{\rm odd}(y)\,dy$ vanishes outside the chart. Add $\varepsilon P_{\rm odd}$ to the reference graph height for a sufficiently small fixed $\varepsilon>0$.

For small $\varepsilon$ the contour remains a regular embedding, since this property is open in $C^1$. Translate coordinates so that the singular point is the origin. In these coordinates the new graph height $b$ satisfies $b(0)=0$ and $b'(x)=\varepsilon\operatorname{sgn}(x)/\log(e/|x|)+O(|x|)$ near zero.

\emph{Realization in normalized arclength.} The contour derivative of the perturbed curve lies in every such space by multiplication by smooth factors and composition with the fixed smooth chart. For $0<\sigma<1$, bounded functions in $B^\sigma_{p,q}$ are stable under smooth composition on their range and products, by the difference characterization. Composition with a $C^1$ bi-Lipschitz relabeling is bounded on $B^\sigma_{p,q}$ by interpolation of $L^p$ and $W^{1,p}$, for all $1\le q\le\infty$. Hence normalization and passage to arclength give the stated membership of $\tau_\Gamma$. If $\tau_\Gamma$ belonged to $X_p$, the inverse relabeling and the local smooth slope map $U\mapsto U_2/U_1$ (where $U_1$ is bounded below) would place the localized slope in $X_p$. Subtracting the smooth reference slope and using the lower difference bound in \eqref{eq:odd-log-differences} near zero yields a contradiction.

Lemma~\ref{lem:odd-log-gradient} shows that the initial velocity gradient is unbounded.

\emph{Smooth approximations.} Mollify the continuous contour derivative on the circle. Its mean remains zero, its Besov norms in all the indicated spaces are bounded by the original norms, and it converges uniformly. Integrating with the original base point gives smooth closed contours converging in $C^1$. For small mollification scales they remain embedded with common bounds on the chord--arc constant and the parametrization speed.

For each fixed $1<p<\infty$ and finite $q>1$ the mollified derivatives converge in $B^{1/p}_{p,q}$ by density, and they converge uniformly. The tame composition and product difference estimates then give convergence of the unit tangents in the fixed parametrization.

The normalization maps and their inverses converge in $C^1$ and are uniformly bi-Lipschitz. Composition is strongly continuous on $B^{1/p}_{p,q}$ for finite $q$ by smooth approximation and interpolation, exactly as for $X_p$. This gives the asserted intrinsic convergence for each finite $q>1$. The case $q=\infty$ follows from any finite $q>1$ by embedding.

Their lengths and chord--arc lower bounds in normalized arclength remain bounded away from zero, and the disk-preimage estimate from Lemma~\ref{lem:physical-cauchy-dependence} gives a common bound on the upper Ahlfors constants.

Fix $w\notin\Gamma$. For sufficiently fine mollifications the distance to $w$ is bounded below by $\operatorname{dist}(w,\Gamma)/2$, so the differentiated contour integrals converge there. Given any prescribed gradient size, first choose $w=i\delta$ by \eqref{eq:odd-log-gradient-asymptotic} and then pass to sufficiently fine mollifications. Thus the smooth gradient norms tend to infinity.
\end{proof}

The contributions from the two sides of the odd profile have the same sign. The resulting divergence establishes sharpness at $q=1$ for the instantaneous gradient bound, even among regular $C^1$ contours with controlled geometry. The subsequent regularity of this particular patch is a separate question.
\subsection{Evolution in normalized arclength and continuation}

For a Lagrangian embedding $z$, let $m=|B|>0$ and recall $U=B/m$ and the map $\phi$ of \eqref{eq:positive-arc-map}. If $m_*\le m\le M$ with $m_*>0$, the Lipschitz constants of $\phi$ and its inverse are at most $M/m_*$. Applying the composition estimate of Section~\ref{subsec:positive-arclength} to $\tau=U\circ\phi^{-1}$ and using the difference norm for $U$ gives

\begin{equation}\label{eq:intrinsic-composition}
 \mathcal K_p(\Gamma)\le C_p(m_*,M)(1+\|B\|_{X_p}).
\end{equation}
Lemma~\ref{lem:positive-arc-normalization} applied to a convergent sequence of times gives continuity of $\tau(t)$ in $X_p$, hence of $\mathcal K_p(t)$.

The lower bound on $|B|$ in this argument is essential. Appendix~\ref{supp:normalization} gives a family of rounded squares with bounded norm of the contour derivative, a minimum of $|B|$ tending to zero and unbounded velocity gradients.

To derive the evolution equations for length and unit tangent, we use the transported origin of the parametrization and write $\phi(t)$ for the map $s\mapsto\phi(t,s)$ defined in \eqref{eq:positive-arc-map}. Its inverse is denoted by $\phi(t)^{-1}$. Write $\gamma(t,\xi)=z(t,\phi(t)^{-1}(\xi))$ and $\ell=L/(2\pi)$, so $\gamma_\xi=\ell \tau$. At each fixed time let $\widetilde\gamma=\ell^{-1}\gamma$ and let $\widetilde u$ be the velocity of the patch dilated by $\ell^{-1}$. The Biot--Savart law for unit vorticity gives $\widetilde u(w)=\ell^{-1}u(\ell w)$ at this time. Therefore
\[
 \mathcal V:=\ell^{-1}\partial_\xi(u\circ\gamma)
 =\partial_\xi(\widetilde u\circ\widetilde\gamma)=\mathcal F_0(\tau).
\]
The derivative is with respect to $\xi$ at a fixed time. Thus $\mathcal V$ is the derivative of the fluid velocity along the boundary per unit arclength, not the contour velocity $V[z]$ of Section~\ref{sec:unified-cauchy}. The primitive of $\tau$ determines $\widetilde\gamma$ up to translation, which leaves $\mathcal F_0$ unchanged.
Put $S=\tau\cdot\mathcal V$, the local stretching rate, and denote its mean by
$\langle S\rangle=(2\pi)^{-1}\int_{\mathbb T_{2\pi}}S(\xi)\,d\xi$.
In Lagrangian coordinates $\partial_t\log m=S\circ\phi(t)$. Integrating $\partial_t m$ and changing to normalized arclength gives the identity below. The bound follows from \eqref{eq:cauchy-euler-vector-field} with $B=\tau$, the $L^2$ Cauchy estimate and $\|\tau\|_2=\|\overline \tau^2\|_2=\sqrt{2\pi}$,
\begin{equation}\label{eq:intrinsic-length-production}
 (\log L)'=\langle S\rangle,\qquad
 |(\log L)'|\le C(1+D_2(\mathfrak A(\Gamma))).
\end{equation}
One can also use $C N$ from \eqref{eq:graph-count-cauchy}. Thus a uniform upper Ahlfors bound gives exponential control of length. There is also the direct estimate $L\le\mathfrak A(\Gamma)\operatorname{diam}\Gamma$, obtained by taking a disk of radius just larger than the diameter. The Yudovich velocity bound controls the diameter on finite time intervals.

In normalized arclength, the scalar coefficient of the tangential velocity $a(t,\xi)=-\partial_t\phi(t,\phi(t)^{-1}(\xi))$ accounts for the time-dependent change of parameter: $\partial_t\gamma=u(\gamma)+a\gamma_\xi$. The arclength origin follows a material point, so $a(t,0)=0$. The transport equations are
\begin{equation}\label{eq:intrinsic-tangent-transport}
 a_\xi=\langle S\rangle-S,\qquad
 (\partial_t-a\partial_\xi)\tau=\mathcal V-S\tau=\varpi J\tau,\qquad \varpi=J\tau\cdot \mathcal V,
\end{equation}
where $J$ is counterclockwise rotation by $\pi/2$. We interpret the second equation along characteristics, since $\tau$ need not be differentiable with respect to $\xi$. Differentiating $\partial_s\phi(t,s)=m(t,s)/\ell(t)$ in time and using $\ell'/\ell=\langle S\rangle$ gives
\[
 \partial_s\partial_t\phi(t,s)=(S(t,\phi(t,s))-\langle S\rangle(t))\partial_s\phi(t,s).
\]
Along $\xi=\phi(t,s)$, $\tau(t,\phi(t,s))=U(t,s)$ and $U_t=(I-U\otimes U)\partial_s(u\circ z)/m$. Here $I$ is the identity on the plane and $U\otimes U$ is the orthogonal projection onto the direction $U$. These equations yield \eqref{eq:intrinsic-tangent-transport} with the stated sign of the transport. In particular $\|\mathcal V\|_\infty\le\lambda$ and $\|a_\xi\|_\infty\le2\lambda$.

On a compact interval of critical existence $\tau$ is continuous in $X_p$ and has mean zero since $\gamma_\xi=\ell \tau$ and $\gamma$ is periodic. The zero-mean primitives of $\tau(t)$ vary continuously in $C^1$ and are regular embeddings. Compactness gives a common positive chord--arc lower bound for these unit-speed parametrizations. By \eqref{eq:cauchy-physical-lip}, $\mathcal V(t)=\mathcal F_0(\tau(t))$ is continuous in $X_p$. The algebra property then gives continuity of $S$ and $\mathcal V-S\tau$ in $X_p$.

The transport term in the tangent equation involves a time-dependent change of arclength parameter. A bound for composition in an arbitrary equivalent Besov norm would introduce a fixed multiplicative constant even over very short time intervals. We use the real interpolation norm to obtain a bound with prefactor one.
For this part of the proof use $X_p^\sharp=(L^p,W^{1,p})_{1/p,1}$ with the norm
\[
 \|f\|_{X_p^\sharp}=\int_0^\infty r^{-1/p}K(r,f;L^p,W^{1,p})\,\frac{dr}{r},
\quad K(r,f)=\inf_{f=f_0+f_1}(\|f_0\|_p+r\|f_1\|_{W^{1,p}}),
\]
where $\|f\|_{W^{1,p}}=\|f\|_p+\|f'\|_p$. This norm, the difference norm in Section~\ref{sec:unified-cauchy} and the fixed dyadic norm are equivalent with constants depending only on $p$ and the partition. Put $\mathcal K_p^\sharp(t)=\|\tau(t)\|_{X_p^\sharp}$.

If $\Phi$ is an orientation-preserving $C^1$ circle diffeomorphism with $e^{-b}\le\Phi'\le e^b$, change of variables gives
\[
 \|f\circ\Phi\|_p\le e^{b/p}\|f\|_p,\qquad
 \|(f\circ\Phi)'\|_p\le e^{(1-1/p)b}\|f'\|_p.
\]
For the second inequality the weight after the change of variables is $(\Phi'\circ\Phi^{-1})^{p-1}$. Thus the composition operator $P_\Phi f=f\circ\Phi$ has endpoint bounds $M_0=e^{b/p}$ and $M_1=e^{b\max\{1/p,1-1/p\}}$. For each decomposition in the definition of $K$, linearity of $P_\Phi$ gives $K(r,P_\Phi f)\le M_0K(rM_1/M_0,f)$. Integrating and changing variable yields
\begin{equation}\label{eq:exact-composition}
 \|P_\Phi f\|_{X_p^\sharp}\le M_0^{1-1/p}M_1^{1/p}\|f\|_{X_p^\sharp}
 \le e^{C_pb}\|f\|_{X_p^\sharp}.
\end{equation}
Importantly, the bound in \eqref{eq:exact-composition} tends to one as $b\downarrow0$, as required for estimates on arbitrarily short intervals. The flow of $-a$ on $[t_a,t]$ and its inverse satisfy the derivative bounds above with $b=\int_{t_a}^t\|a_\xi(t')\|_\infty\,dt'$. Strong continuity of composition and continuity of the source justify the characteristic formula for \eqref{eq:intrinsic-tangent-transport} in $X_p$. We estimate the transported data in the exact norm throughout, using norm equivalence only for the coefficients, the source and the final comparison with the dyadic norm.

Put $g_\tau=\overline \tau^2$. The Cauchy representation of $\mathcal V$ gives $\|\mathscr C_\gamma g_\tau\|_\infty\le\pi+4\pi\lambda$. Together with the Besov product estimate this yields
\[
 \|\mathcal V\|_{X_p}+\|\mathcal V-S\tau\|_{X_p}
 \le C_p(1+D_p(\mathfrak A)+\lambda)(1+\mathcal K_p).
\]
Here $\|g_\tau\|_{X_p}\le C_p\mathcal K_p$ since $|\tau|=1$. For the projection term we use $S=\tau\cdot \mathcal V$ and $\|S\|_\infty\le\|\mathcal V\|_\infty\le\lambda$ twice, obtaining
\[
 \|S\tau\|_{X_p}\le C_p(\|S\|_{X_p}+\lambda\mathcal K_p)
 \le C_p(\|\mathcal V\|_{X_p}+\lambda\mathcal K_p).
\]
The graph estimate \eqref{eq:graph-count-cauchy} allows us to replace $D_p(\mathfrak A)$ by $C_pN$ in the source bound. Using the first form of the bound in the characteristic formula and applying Gronwall's inequality gives, on every compact interval $[t_a,t]$ of existence,
\begin{equation}\label{eq:intrinsic-growth}
 1+\mathcal K_p^\sharp(t)\le (1+\mathcal K_p^\sharp(t_a))\exp\left(C_p\int_{t_a}^t[1+D_p(\mathfrak A(\Gamma_{t'}))+\lambda(t')]\,dt'\right).
\end{equation}
The coefficients are measurable and locally bounded in time. Lower semicontinuity of arclength on open disks shows that $\mathfrak A$ is lower semicontinuous under $C^1$ convergence of embeddings. The seminorm $\lambda$ is the supremum of spatial difference quotients of the continuous velocity. In the graph estimate we can use the continuous upper bound $C_p(1+\mathcal K_p^p)$ for $N$.

Combining the estimates for the right-hand side and the transport with \eqref{eq:explicit-intrinsic-lambda} gives the integral comparison inequality
\begin{equation}\label{eq:intrinsic-polynomial-growth}
 Y(t)\le Y(t_a)+C_p\int_{t_a}^t Y(t')^{p+2}\,dt',\qquad Y=1+\mathcal K_p^\sharp.
\end{equation}
To see this directly, use the graph bound $N\le C_p(1+\mathcal K_p^p)$ and take $b=C_pY^{p+1}$ and $f=C_pY^{p+2}$ as continuous majorants for the transport exponent per unit time and the source norm, respectively. On every subinterval $[u,v]$ the characteristic formula gives
\[
 Y(v)\le e^{\int_u^v b(r)\,dr}Y(u)
       +\int_u^v e^{\int_s^v b(r)\,dr}f(s)\,ds.
\]
Subtract $Y(u)$, divide by $v-u$ and let $v\downarrow u$. The upper right Dini derivative $D^+Y(u)=\limsup_{h\downarrow0}(Y(u+h)-Y(u))/h$ satisfies
\[
 D^+Y(u)\le b(u)Y(u)+f(u)\le C_pY(u)^{p+2}.
\]
To deduce the integral inequality, subtract $C_p\int_{t_a}^uY(r)^{p+2}\,dr+\eta(u-t_a)$ from $Y(u)$, with $\eta>0$. The resulting continuous function has strictly negative upper right derivative. If it increased between two points, its minimum on that interval would occur before the right endpoint, a contradiction. Letting $\eta\downarrow0$ proves \eqref{eq:intrinsic-polynomial-growth}. Scalar comparison now gives

\[
 Y(t)\le Y(t_a)\bigl[1-(p+1)C_p(t-t_a)Y(t_a)^{p+1}\bigr]^{-1/(p+1)}
\]
as long as the bracket is positive and the solution exists. By norm equivalence the comparison remains finite for a time $c_p(1+\mathcal K_p(t_a))^{-(p+1)}$ if $c_p$ is sufficiently small. When $\mathfrak A\le A_*$, the linear gradient estimate allows us to take $b=C_p(A_*)Y$ and $f=C_p(A_*)Y^2$. The same argument gives the stronger comparison
\[
 Y(t)\le Y(t_a)+C_p(A_*)\int_{t_a}^tY(t')^2\,dt'.
\]

Even with uniform bounds on chord--arc distortion, length and the upper Ahlfors constant, the ambient Lipschitz seminorm can grow at least linearly in $\mathcal K_p$ along rounded convex squares (Appendix~\ref{supp:static-log}, Remark~\ref{rem:critical-log-obstruction}).

\begin{proof}[Proof of Theorem~\ref{thm:critical-continuation}]
Write $X_p=B^{1/p}_{p,1}$. Continuation across $T_*$ implies boundedness of the critical norm and a positive chord--arc lower bound, by continuity in $X_p\hookrightarrow C^0$ of the contour derivative. The chord--arc lower bound changes by at most the uniform norm of the derivative difference. The intrinsic tangent norm is continuous on the compact extended interval by the composition argument above. Proposition~\ref{prop:intrinsic-critical-gradient} therefore bounds the ambient Lipschitz seminorm up to $T_*$. Thus (i) implies both (ii) and (iii).

Under (ii), with constants $c_*,K_*$ as in the theorem, \eqref{eq:cauchy-physical-size} yields $\|B_t(t)\|_{X_p}\le C_p(c_*,K_*)$. The trajectory is therefore Cauchy in $X_p$ as $t\uparrow T_*$. Its limit has zero mean and retains the chord--arc lower bound, by the uniform derivative convergence. The physical mean position converges by the Yudovich velocity bound on a finite interval (the patch area is conserved). The limiting primitive with this mean is a nondegenerate Jordan embedding, and its orientation is positive by continuity of the winding number. Theorem~\ref{thm:critical-local} restarts the Lagrangian evolution at this embedding. Uniqueness of the Yudovich flow and of the contour equation identifies the concatenated solution. In particular the contour derivative is locally $C^1$ in time across the joining point, by continuity of its vector field. This proves (i).

Under (iii), the forward and backward pairwise Gronwall inequalities for the physical flow give
\[
 \mathfrak c(t)\ge\mathfrak c(0)e^{-\int_0^t\lambda(t')\,dt'},\qquad
 \|B(t)\|_\infty\le \|B_0\|_\infty e^{\int_0^t\lambda(t')\,dt'}.
\]
Hence $c,M$ in \eqref{eq:cauchy-geometry} can be fixed for all $t<T_*$. Apply \eqref{eq:cauchy-physical-tame} with $\theta=1/p$ and Gronwall to obtain
\[
 1+\|B(t)\|_{X_p}\le (1+\|B_0\|_{X_p})
 \exp\left(C_p(c,M)\int_0^t(1+\lambda(t'))\,dt'\right).
\]
This proves (ii) from (iii). To finish the equivalences, observe that (i) gives (v) by compactness of the extended interval, and (v) gives (iv) by \eqref{eq:intrinsic-composition}. Finally, (iv) implies (iii) by \eqref{eq:explicit-intrinsic-lambda}.

More generally, integrability of $\Psi_p(\mathcal K_p)$ implies (iii). If $\mathfrak A$ is bounded, the first estimate in \eqref{eq:intrinsic-gradient} shows that integrability of $\mathcal K_p$ suffices. At a finite maximal time, failure of (iii) gives divergence of the Lipschitz integral, and failure of (v) gives the stated alternative for the contour derivative and the minimum of $|B|$.

\emph{Lifespan in normalized arclength.}
Parametrize the initial curve by normalized arclength and dilate by $\ell_0^{-1}$. This fixed dilation preserves Euler time and gives $|B_0|=1$ and $\|B_0\|_{X_p}=\mathcal K_p(0)\le K$. Start the solution by Theorem~\ref{thm:critical-local}. For sufficiently small $c_p$, \eqref{eq:intrinsic-polynomial-growth} bounds the intrinsic norm up to $ t_p(K)=c_p(1+K)^{-(p+1)}$ as long as the solution exists. A maximal endpoint at or before $ t_p(K)$ would contradict (iv). Estimate \eqref{eq:explicit-intrinsic-lambda} then bounds $\lambda$, so each initial chord retains at least the fraction $\exp(-\int_0^t\lambda)$ of its length.

Restart at any $t<T_*$ in normalized arclength, using the dilation $\ell(t)^{-1}$. At elapsed time $h$, undo the dilation and compose with the fixed map $\phi(t)$ to return to the original Lagrangian parametrization. If $\widetilde B$ is the restarted derivative, the resulting derivative is
\[
 \ell(t)\widetilde B(h,\phi(t,s))\,\partial_s\phi(t,s).
\]
Since $\partial_s\phi(t)=m(t,\cdot)/\ell(t)\in X_p$ and composition by $\phi(t)$ is bounded on $X_p$, this product is $C^1$ in $h$ with values in $X_p$. The curve stays nondegenerate. Uniqueness of the Yudovich flow identifies the two solutions on the common interval. Maximality therefore forces $T_*-t\ge t_p(\mathcal K_p(t))$. Solving for $1+\mathcal K_p(t)$ gives the rate in \eqref{eq:intrinsic-lifespan} and hence $\mathcal K_p(t)\to\infty$ as $t\uparrow T_*$.

If $\mathfrak A\le A_*$ on the original maximal interval, the quadratic comparison after \eqref{eq:intrinsic-polynomial-growth} bounds $\mathcal K_p$ for a time $c_p(A_*)/(1+\mathcal K_p(t))$ from $t$, or until the endpoint if it comes sooner. The latter possibility would contradict (iv). This proves the stronger conditional rate using the Ahlfors bound only on the original interval.

\end{proof}

\section{Multiscale data and failure of geometric continuity}\label{sec:multiscale-instability}

We prove both parts of Theorem~\ref{thm:main-instability} by varying the amplitude of a single family of perturbations. The relevant time scale follows from a Taylor estimate uniform in a neighborhood of the reference curve. When the initial critical norm grows, this estimate detects separation at times tending to zero. With bounded critical norms it gives a common interval on which we can compare the tangents at each positive time.

\subsection{A short-time Taylor estimate}
\label{subsec:short-taylor}

Fix a regular $C^1$ embedding $z_*$ and a sufficiently small $C^0$ ball of radius $r$ about $B_*=\partial_s z_*$ in the space of continuous zero-mean derivatives. The corresponding primitives, modulo translations, have common bounds on the chord--arc constant and the parametrization speed as in Lemma~\ref{lem:physical-cauchy-dependence}. For $B=z_s\in X_p$ in this neighborhood, there are constants $C_s,C_\infty,C_m$, depending only on the neighborhood and $p$, such that
\begin{align}
 \|\mathcal F_0(B)\|_{X_p}&\le C_s(1+\|B\|_{X_p})^2,\label{eq:negative-size}\\
 \|\mathcal F_0(B)\|_\infty&\le C_\infty(1+\|B\|_{X_p}),\label{eq:negative-infty}\\
 \|\mathcal F_0(B_1)-\mathcal F_0(B_2)\|_\infty
 &\le C_m\bigl(\|B_1-B_2\|_{X_p}
 +Q\|B_1-B_2\|_\infty\bigr),\label{eq:negative-mixed}
\end{align}
where $Q=1+\|B_1\|_{X_p}+\|B_2\|_{X_p}$. The size bounds follow from~\eqref{eq:cauchy-euler-vector-field}, the uniform $X_p$ Cauchy estimate and the tame product rule. The mixed estimate \eqref{eq:negative-mixed} makes explicit the dependence on the critical norms more precisely than the local Lipschitz estimate in $X_p$. This will give a Taylor remainder quadratic in $Q_0$. For this estimate put $g_j=\overline{B_j}/B_j$ and $G_j=\mathscr C_{z_j}g_j$. The decomposition
\[
 G_1-G_2=(\mathscr C_{z_1}-\mathscr C_{z_2})g_1
 +\mathscr C_{z_2}(g_1-g_2)
\]
combined with the smooth-composition estimate
\[
 \|g_1-g_2\|_{X_p}\le C\bigl(\|B_1-B_2\|_{X_p}+Q\|B_1-B_2\|_\infty\bigr)
\]
gives the same bound on $G_1-G_2$. To estimate the product in \eqref{eq:cauchy-euler-vector-field}, write
\[
 \overline B_1\overline G_1-\overline B_2\overline G_2
 =(\overline B_1-\overline B_2)\overline G_1
  +\overline B_2(\overline G_1-\overline G_2).
\]
The first term has uniform norm at most $CQ\|B_1-B_2\|_\infty$. For the second, use $\|B_2\|_\infty\le M$ and the bound on $G_1-G_2$ in $X_p\hookrightarrow L^\infty$. This proves \eqref{eq:negative-mixed} with a linear dependence on $Q$, which determines the time scale below.

\begin{lemma}[Uniform local Taylor estimate]\label{lem:negative-taylor}
There exist $c_0,C_R>0$ depending on the fixed geometric neighborhood and $p$ such that, for every smooth solution starting sufficiently close to $z_*$ in $C^1$, with $Q_0=1+\|B(0)\|_{X_p}$, one has for $0\le t\le c_0/Q_0$
\begin{align}
1+\|B(t)\|_{X_p}&\le2Q_0,\label{eq:neg-taylor-1}\\
\|B(t)-B(0)\|_\infty&\le2C_\infty tQ_0,\label{eq:neg-taylor-2}\\
\|B(t)-B(0)\|_{X_p}&\le4C_stQ_0^2,\label{eq:neg-taylor-3}\\
\|B(t)-B(0)-t\mathcal F_0(B(0))\|_\infty&\le C_Rt^2Q_0^2.\label{eq:neg-taylor-4}
\end{align}
If $\|B(0)-B_*\|_\infty\le r/4$, one may take
\[
 c_0=\min\{(4C_s)^{-1},\,r/(8C_\infty)\},\qquad C_R=\tfrac12 C_m(4C_s+6C_\infty).
\]
\end{lemma}
\begin{proof}
Until the first exit from the ball, $Q(t)=1+\|B(t)\|_{X_p}$ satisfies $Q(t)\le Q_0+C_s\int_0^t Q(t')^2\,dt'$. Scalar comparison gives $Q(t)\le2Q_0$ up to $(2C_sQ_0)^{-1}$. Integrating \eqref{eq:negative-size} and \eqref{eq:negative-infty} gives the second and third estimates. For $t\le c_0/Q_0$ the displacement in the uniform norm is at most $2C_\infty c_0\le r/4$, so there is no earlier exit. Since $1+\|B(t')\|_{X_p}+\|B(0)\|_{X_p}\le3Q_0$ for $0\le t'\le t$, \eqref{eq:negative-mixed} gives
\[
 \|\mathcal F_0(B(t'))-\mathcal F_0(B(0))\|_\infty
 \le C_m(4C_s+6C_\infty) t' Q_0^2.
\]
Integration in $ t'$ proves \eqref{eq:neg-taylor-4}. Classical smooth patch persistence \cite{BC1993,C1993} ensures existence throughout this comparison interval.
\end{proof}

\subsection{Local graph parametrization of the reference curve}

Let $\Gamma_*^0$ be a positively oriented regular $C^1$ Jordan curve with intrinsic unit tangent in $X_p$. Fix any $P\in\Gamma_*^0$ and choose normalized arclength $\gamma$ with $\gamma(0)=P$. Rotate the axes so the tangent at $P$ points in the positive horizontal direction. We choose a Lagrangian parameter that agrees near $P$ with the horizontal displacement from $P$. Take a smooth cutoff $0\le\chi\le1$ supported where $\operatorname{Re}\gamma_\xi>0$, equal to one near zero, and set
\[
 k=\frac{2\pi-\int_{\mathbb T_{2\pi}}\chi\,\operatorname{Re}\gamma_\xi}{\int_{\mathbb T_{2\pi}}(1-\chi)},\qquad
 b=\chi\operatorname{Re}\gamma_\xi+(1-\chi)k,
 \qquad \Phi(\xi)=\int_0^\xi b(v)\,dv.
\]
Shrinking the support of $\chi$ makes $k>0$. Then $b\in X_p$ is bounded above and away from zero. Since $\Phi(\xi+2\pi)=\Phi(\xi)+2\pi$, this increasing lift induces a circle diffeomorphism. The translated curve $z_*^0=(\gamma-P)\circ\Phi^{-1}$ has derivative $(\gamma_\xi/b)\circ\Phi^{-1}\in X_p$. Near the origin,
\begin{equation}\label{eq:neg-graph}
 z_*^0(s)=s+ih(s),\qquad h(0)=h'(0)=0.
\end{equation}
Choose intervals $I_0\Subset I_1$ containing the origin within this graph chart, and let $\varrho$ be a nondecreasing modulus of continuity of $h'$ on $I_1$. Thus $\varrho(r)\to0$ as $r\downarrow0$.

Fix a smooth cutoff $\chi_0$ supported in $I_1$ and equal to one on $I_0$. Choose $\varepsilon_*>0$ such that $I_0+[-\varepsilon_*,\varepsilon_*]\subset I_1$. For $0<\varepsilon\le\varepsilon_*$, let $\eta_\varepsilon$ be an even nonnegative periodic mollifier of mass one supported in $[-\varepsilon,\varepsilon]$, and set
\begin{equation}\label{eq:neg-smoothing}
 b_\varepsilon=\operatorname{Im}(\eta_\varepsilon*\partial_s z_*^0)(0),\qquad
 z_\varepsilon(s)=(\eta_\varepsilon*z_*^0)(s)-(\eta_\varepsilon*z_*^0)(0)
 -ib_\varepsilon s\chi_0(s).
\end{equation}
Here $s\chi_0(s)$ is periodically extended and vanishes away from the chart. Then $z_\varepsilon(0)=0$, $(\partial_s z_\varepsilon)(0)=1$, and $\partial_s z_\varepsilon\to\partial_s z_*^0$ in $X_p$, since $b_\varepsilon\to0$ and mollification converges strongly in $X_p$. Reducing $\varepsilon_*$ if necessary, these are regular embeddings with common bounds on the chord--arc constant and the parametrization speed. On $I_0$ we have $z_\varepsilon=s+ih_\varepsilon$ and
\begin{equation}\label{eq:neg-common-modulus}
 |h_\varepsilon'(s)|\le\varrho(|s|),\qquad
 |h_\varepsilon(s)|\le |s|\varrho(|s|),
\end{equation}
uniformly for $0<\varepsilon\le\varepsilon_*$. This follows from
\[
 h_\varepsilon'(s)=\int\eta_\varepsilon(v)
 \bigl(h'(s-v)-h'(-v)\bigr)\,dv,
\]
and both arguments lie in $I_1$. In particular, smoothing the reference preserves the modulus bound needed near the marked point, uniformly in $\varepsilon$. We can therefore choose the smoothing scale independently of the scales of the perturbations below.

\subsection{Dyadic perturbations and critical Besov bounds}

The perturbations are supported on disjoint intervals on one side of the marked point. Their uniform size is controlled by one amplitude, whereas their contribution to the singular integral at the marked point grows with the number of intervals. Choose $r_0>0$ with $[-r_0,r_0]\subset I_0$, $\psi\in C_c^\infty((1,3/2))$ nonnegative and nonzero, and $\zeta\in C_c^\infty((r_0/2,3r_0/4))$ nonnegative with $\int\zeta=1$. Fix $j_0$ with $(3/2)2^{-j_0}<r_0/4$ and define
\begin{align}
 a_N&>0,\qquad A_N=Na_N,\label{eq:neg-scales}\\
 d_N&=a_N\left(\int\psi\right)\sum_{j=j_0}^{j_0+N-1}2^{-j},\notag\\
 g_N(s)&=a_N\sum_{j=j_0}^{j_0+N-1}\psi(2^js)-d_N\zeta(s),\qquad
 f_N(s)=\int_{-\infty}^s g_N(v)\,dv.\label{eq:neg-atoms}
\end{align}
We use either $a_N=\log(N+1)/N$ or $a_N=1/N$. We keep $a_N$ explicit until we compare the evolutions. Both choices satisfy $a_N\to0$, $A_N\ge c>0$ and $a_N N^{1/q}\to0$ for $q>1$. The correction $d_N\zeta$ makes $\int g_N=0$, so the function $f_N$ is smooth and compactly supported in the chart. For every $j\ge j_0$ the atom is supported in $(2^{-j},(3/2)2^{-j})\subset(0,r_0/4)$. Consecutive supports are disjoint since $(3/2)2^{-(j+1)}<2^{-j}$, and the correction term is supported in $(r_0/2,3r_0/4)$. In particular both $f_N$ and $g_N$ vanish on $(-\infty,\ell_N]$, where $\ell_N=2^{-(j_0+N-1)}$, and on $[3r_0/4,\infty)$. Therefore
\begin{equation}\label{eq:neg-smallness}
 \|g_N\|_\infty\le Ca_N,\qquad |f_N(s)|\le Ca_Ns\quad(s>0).
\end{equation}
For $Y_{p,q}=B^{1/p}_{p,q}(\mathbb T_{2\pi})$ and $1\le q\le\infty$, the Littlewood--Paley estimates give
\begin{equation}\label{eq:neg-besov}
 \|g_N\|_{Y_{p,q}}\le C_{p,q}a_N(N^{1/q}+1),
 \qquad \|g_N\|_{X_p}\le C_p A_N.
\end{equation}
For $k\le j$, Young's inequality and the $L^1$ norm of the atom give
\[
 2^{k/p}\|\Delta_k[\psi(2^j\cdot)]\|_p\le C2^{k-j}.
\]
On the high-frequency side $k\ge j$, two derivatives and the band multiplier give
\[
 2^{k/p}\|\Delta_k[\psi(2^j\cdot)]\|_p
 \le C2^{-(2-1/p)(k-j)}.
\]
The two geometric bounds are summable as functions of $k-j$. Young's inequality for sequences therefore bounds the $\ell^q$ norm of the weighted blocks of the sum by the $\ell^q$ norm of $N$ consecutive unit entries, namely $N^{1/q}$ (with value one for $q=\infty$). The low block and the compensating cutoff add $O(a_N)$. For either choice of amplitude the perturbations converge to zero in the weaker initial norm for every fixed $q>1$. Their critical norm is bounded above by $C_p A_N$.

Choose any sequence $\varepsilon_N\downarrow0$ sufficiently small and define
\begin{equation}\label{eq:neg-perturbed-curve}
 z_{*,N}^0=z_{\varepsilon_N},\quad
 z_N^0=z_{*,N}^0+if_N,\qquad B_N^0=\partial_s z_N^0=\partial_s z_{*,N}^0+ig_N.
\end{equation}
The curves are smooth, positively oriented regular Jordan embeddings for $N$ large. The two parametrizations and their derivatives agree at $s=0$,
\begin{equation}\label{eq:neg-marked}
 z_N^0(0)=z_{*,N}^0(0)=z_*^0(0)=0,
 \qquad B_N^0(0)=(\partial_s z_{*,N}^0)(0)=B_*^0(0)=1.
\end{equation}
For each $1<q\le\infty$ we have $\|z_N^0-z_*^0\|_{C^1}+\|\partial_s z_N^0-\partial_s z_*^0\|_{Y_{p,q}}\to0$. At the critical index $q=1$ the estimate is
\begin{equation}\label{eq:neg-KN}
 Q_N:=1+\|B_N^0\|_{X_p}\le C_Q A_N
\end{equation}
with $C_Q$ depending only on $p$, the fixed reference and the cutoffs.

\subsection{Initial time derivatives near a curved reference boundary}

We next compare the initial values of $\partial_t B$ at the common marked point. Only continuity of the reference tangent is needed here: its modulus controls the error from replacing the local graph by its tangent line. Define
\[
 \kappa_\psi=\frac1{2\pi}\int_1^{3/2}\frac{\psi(v)}v\,dv>0,
 \qquad \mu_{k,N}=\frac1N\sum_{j=j_0}^{j_0+N-1}
 \varrho(2^{1-j})^k\quad(k=1,2).
\]
Since $\varrho(r)\to0$ at the origin, both Ces\`aro means $\mu_{1,N}$ and $\mu_{2,N}$ tend to zero, regardless of the rate of decay. Denote by $\Delta\mathcal F_N=\mathcal F_0(B_N^0)-\mathcal F_0(\partial_s z_{*,N}^0)$ the difference of the initial values of $\partial_t B$. We estimate this difference at $s=0$.
\begin{proposition}[Difference of initial time derivatives]\label{prop:negative-production}
For constants independent of $N$ and $\varepsilon_N$,
\begin{align}
 \left|\operatorname{Im}\Delta\mathcal F_N(0)-\kappa_\psi A_N\right|
 &\le CA_N\bigl(N^{-1}+a_N^2+\mu_{2,N}\bigr),\label{eq:neg-production-im}\\
 \left|\operatorname{Re}\Delta\mathcal F_N(0)\right|
 &\le CA_N\bigl(N^{-1}+a_N+\mu_{1,N}\bigr).\label{eq:neg-production-re}
\end{align}
\end{proposition}
\begin{proof}
Put $h_N=h_{\varepsilon_N}$ and, for $s>0$,
\[
 P_N(s)=\frac{s}{s^2+(h_N(s)+f_N(s))^2},\qquad
 P_{*,N}(s)=\frac{s}{s^2+h_N(s)^2}.
\]
The two parametrizations and their derivatives agree at $s=0$ by~\eqref{eq:neg-marked}. They also agree outside the support of the perturbation, so the contributions from that part of the contour cancel exactly in the difference. At the evaluation point the derivative is $1$, and on the perturbed arc of integration $z_N^0(s)=s+i(h_N(s)+f_N(s))$. Hence
\[
 \operatorname{Re}\frac{1}{-z_N^0(s)}=-P_N(s),\qquad
 \partial_s z_N^0(s)=1+i(h_N'(s)+g_N(s)).
\]
The minus sign in the real part cancels the factor $-1/(2\pi)$ in the differentiated logarithmic potential. Subtracting the corresponding reference expression gives
\begin{align}
 2\pi\operatorname{Im}\Delta\mathcal F_N(0)
 &=\int_0^{r_0}P_N(s)g_N(s)\,ds
 +\int_0^{r_0}(P_N-P_{*,N})(s)h_N'(s)\,ds,\label{eq:neg-exact-im}\\
 2\pi\operatorname{Re}\Delta\mathcal F_N(0)
 &=\int_0^{r_0}(P_N-P_{*,N})(s)\,ds.\label{eq:neg-exact-re}
\end{align}
For each fixed $N$ the integrands vanish near zero, so both identities involve ordinary integrals. By~\eqref{eq:neg-common-modulus} and~\eqref{eq:neg-smallness},
\[
 |P_N(s)-s^{-1}|\le C\frac{\varrho(s)^2+a_N^2}{s},\qquad
 |P_N(s)-P_{*,N}(s)|\le C\frac{a_N\varrho(s)+a_N^2}{s}.
\]
The first inequality controls the error in the $g_N$ contribution. The second follows from the exact difference of squares in the denominators. Since the integrands in the difference vanish below $\ell_N$, only $[\ell_N,r_0]$ contributes. By monotonicity of $\varrho$ and the dyadic decomposition of $[\ell_N,2^{1-j_0}]$, for $k=1,2$,
\[
 \int_{\ell_N}^{r_0}\frac{\varrho(s)^k}{s}\,ds
 \le C_k+(\log 2)\sum_{j=j_0}^{j_0+N-1}\varrho(2^{1-j})^k
 =C_k+(\log 2)N\mu_{k,N}.
\]
Here the part beyond the dyadic range is fixed, if nonempty, and $C_k$ is independent of $N$. Also $\int_{\ell_N}^{r_0}ds/s\le CN$. The change of variable $v=2^js$ gives the same integral $\int_1^{3/2}\psi(v)\,dv/v$ for every atom. Since $|d_N|\le Ca_N$ and the correction term stays away from zero,
\[
 \int_0^{r_0}\frac{g_N(s)}s\,ds=2\pi\kappa_\psi A_N+O(a_N).
\]
For the first error in \eqref{eq:neg-exact-im}, use $\|g_N\|_\infty\le Ca_N$ and the bound on $P_N-s^{-1}$. For the second error use $|h_N'|\le\varrho$ and the difference of the two kernels. Writing $I_k=\int_{\ell_N}^{r_0}\varrho(s)^k\,ds/s$ and $I_0=\int_{\ell_N}^{r_0}ds/s$, the respective errors are at most
\[
 C(a_N I_2+a_N^3 I_0),\qquad C(a_N I_2+a_N^2 I_1).
\]
The inequality $a_N\varrho\le(\varrho^2+a_N^2)/2$ controls the last mixed term by $a_N^2 I_1\le(a_N I_2+a_N^3 I_0)/2$. The real part in \eqref{eq:neg-exact-re} is at most $C(a_N I_1+a_N^2 I_0)$. Substituting the bounds on $I_k$ and adding the contribution of the correction term gives \eqref{eq:neg-production-im} and \eqref{eq:neg-production-re}, with constants uniform in the smoothing scale. Here we used only the common modulus $\varrho$ and its decay to zero.
\end{proof}

\subsection{Geometric separation at times tending to zero}

For part (i) of Theorem~\ref{thm:main-instability}, take $a_N=\log(N+1)/N$ and $A_N=\log(N+1)$. Fix $0<\rho\le1/4$ smaller than the remaining radius of the geometric neighborhood and the horizontal derivative margin of the graph chart. After fixing $c_0,C_\infty,C_R,C_Q$ and $\kappa_\psi$, choose
\begin{equation}\label{eq:neg-choice-tau}
 0< c_{\mathrm{sep}}\le\min\left\{1,\frac{c_0}{C_Q},
 \frac{\rho}{8C_\infty C_Q},
 \frac{\kappa_\psi}{16C_RC_Q^2}\right\}.
\end{equation}
These constants depend on the fixed critical reference curve, $p$ and the cutoffs, but not on $N$ or the smoothing parameter. Set
\begin{equation}\label{eq:neg-time}
 t_N=\frac{c_{\mathrm{sep}}}{A_N}=\frac{c_{\mathrm{sep}}}{\log(N+1)}.
\end{equation}
The Taylor lemma applies, because $t_N\le c_0/Q_N$. For the smooth approximations of the reference curve, whose critical norms are uniformly bounded, the initial derivative at $s=0$ equals $1$. Thus the vector $B$ there differs from $1$ by $O(t_N)$, independently of $N$. Combining Proposition~\ref{prop:negative-production} with the Taylor estimate for both curves gives
\begin{align}
 \operatorname{Im}B_N(t_N,0)&=\kappa_\psi c_{\mathrm{sep}}+O( c_{\mathrm{sep}}^2)+o_N(1),\label{eq:neg-time-im}\\
 \operatorname{Re}B_N(t_N,0)&=1+O( c_{\mathrm{sep}}^2)+o_N(1).\label{eq:neg-time-re}
\end{align}
By \eqref{eq:neg-choice-tau}, the Taylor remainder for the perturbation is at most $C_RC_Q^2 c_{\mathrm{sep}}^2\le\kappa_\psi c_{\mathrm{sep}}/16$, and the derivative moves by at most $2C_\infty C_Q c_{\mathrm{sep}}\le\rho/4$ in the uniform norm. Fix such a $ c_{\mathrm{sep}}$ and take $N$ large enough that the combined errors from Proposition~\ref{prop:negative-production} and the reference approximations are below $\kappa_\psi c_{\mathrm{sep}}/4$. Then $\operatorname{Im}B_N(t_N,0)\ge\kappa_\psi c_{\mathrm{sep}}/2$. The horizontal derivative, initially one throughout a fixed graph subarc, stays between $1/2$ and $2$ there. In particular, at the marked point the slope satisfies
\[
 \frac{\operatorname{Im}B_N(t_N,0)}{\operatorname{Re}B_N(t_N,0)}
 \ge b_0:=\kappa_\psi c_{\mathrm{sep}}/4>0.
\]

The common area bound gives a uniform bound on the fluid velocities. Splitting the Biot--Savart kernel at radius $R$ gives $\|u\|_\infty\le C(R+|\Omega|/R)$. Consequently the positions of the transported boundary points move at most $Vt$ with a common constant $V$. For the critical reference $B_*(t)$, the local Lipschitz regularity in time from Theorem~\ref{thm:critical-local} gives $\|B_*(t)-B_*^0\|_\infty\le C_*t$ on its short existence interval. Choose a fixed closed parameter subinterval of the initial graph chart with zero in its interior. The positive horizontal derivative bounds on this interval imply strict horizontal monotonicity for both evolved arcs.

Their endpoints move by $O(t_N)$, so the horizontal projections contain a common fixed open interval $I$ about zero for all large $N$.

After shrinking the spatial chart if necessary, the remainder of the reference contour outside a slightly larger parameter interval stays away from this chart, by compactness and injectivity. Initial uniform convergence and the uniform displacement bound give the same property for the perturbed contours. Hence the local graphs are well defined over $I$. If $x_N=\operatorname{Re}z_N(t_N,0)$, then $|x_N|\le Vt_N$ and $x_N\in I$.

Write $s_N$ for the label of the reference graph point with abscissa $x_N$ at time $t_N$. Since its initial abscissa was $s_N$, we have $|s_N|\le |x_N|+Vt_N\le2Vt_N$. The slope there satisfies
\begin{equation}\label{eq:neg-ref-slope}
 |\partial_xb_*^{\rm evol}(t_N,x_N)|\le C\bigl(t_N+\varrho(2Vt_N)\bigr)\longrightarrow0.
\end{equation}
At this same abscissa $x_N$ the perturbed slope is at least $b_0$, so
\begin{equation}\label{eq:neg-graph-sep}
 \sup_{x\in I}|\partial_xb_N^{\rm evol}(t_N,x)-\partial_xb_*^{\rm evol}(t_N,x)|
 \ge b_0/2
\end{equation}
for large $N$. The supremum estimate uses only the single abscissa $x_N\in I$. No lower bound on an interval of fixed length, or common modulus for the perturbed slopes at time $t_N$, is needed.

To obtain a conclusion independent of parametrization, use the
geometric distance defined in~\eqref{eq:geometric-distance}.
At $P_N=z_N(t_N,0)$ the perturbed unit tangent has vertical component at least $\alpha_0=b_0/\sqrt{1+b_0^2}$. For each sufficiently small fixed $\delta>0$, all points of the reference within distance $2\delta$ of the origin have unit-tangent vertical components smaller than $\alpha_0/4$, for all sufficiently large $N$. Choose $\delta<\alpha_0/2$ and ensure $|P_N|<\delta/2$. Any reparametrization for which the sum in \eqref{eq:geometric-distance} is less than $\delta$ would associate $P_N$ with a point of the reference curve within $2\delta$ of the origin. At these two points the unit tangents would differ by at least $3\alpha_0/4>\delta$. This contradiction proves
\begin{equation}\label{eq:neg-intrinsic-sep}
 d_{C^1}^{\mathrm{geom}}(\Gamma_N(t_N),\Gamma_*(t_N))\ge\delta>0.
\end{equation}
If the reference curve is smooth, this proves discontinuity of the trajectory map into the space of curves equipped with the uniform-in-time geometric $C^1$ distance, even when restricted to smooth initial curves. For a nonsmooth critical reference, the same sequence rules out a continuous extension of that restricted map to the reference datum that agrees with its critical evolution.

\subsection{Convergence in normalized arclength}

Both choices of amplitude give convergence of $B_N^0$ to $B_*^0$ in $C^0\cap Y_{p,q}$ for every $1<q\le\infty$ by \eqref{eq:neg-besov} and the convergence of the smoothed reference in $X_p$. All curves have the same marked point. Applying Lemma~\ref{lem:positive-arc-normalization} at time zero gives
\begin{equation}\label{eq:neg-intrinsic-initial}
 |L_N-L_*|+\|\tau_N^0-\tau_*^0\|_\infty
 +\|\tau_N^0-\tau_*^0\|_{Y_{p,q}}\to0.
\end{equation}
The case $q=\infty$ uses smooth approximation only for the reference tangent in $X_p$. The composition bound \eqref{eq:intrinsic-composition} gives $\|\tau_N^0\|_{X_p}\le C(1+\|B_N^0\|_{X_p})$ with $C$ independent of $N$. In particular these norms stay bounded when $A_N=1$. The same sequence works for every $q>1$ at fixed $p$. For a smooth reference one may omit the mollification and use $p=2$ in the Taylor estimate. Then each sequence works simultaneously for every $1<p<\infty$ and $1<q\le\infty$.

For a smooth reference the initial tangents are not bounded in any fixed H\"older class $C^{0,\alpha}$, $0<\alpha<1$. Compare $s=\ell_N$ with $s=v_0\ell_N$ for a fixed $v_0\in(1,3/2)$ such that $\psi(v_0)>0$. The change of the perturbed slope is at least $a_N\psi(v_0)-C\ell_N$, with the correction term absent at both points.

The unit-tangent map on the bounded slope range and the uniformly bi-Lipschitz arclength maps give an intrinsic H\"older seminorm at least $c_\alpha a_N\ell_N^{-\alpha}$ for large $N$. This diverges in both amplitude regimes. Thus the convergence in geometric $C^1$ and the time scale $t_N\asymp1/\log N$ in (i) are consistent with classical global $C^{1,\alpha}$ patch regularity \cite{BC1993,C1993}.

\subsection{Discontinuity at fixed positive times}\label{subsec:fixed-time-instability}

We prove part (ii) of Theorem~\ref{thm:main-instability} using the same graph chart, cutoffs and smooth reference approximations, now with
\[
 a_N=N^{-1},\qquad A_N=1.
\]
In this subsection we write $z_N$ for the Lagrangian evolution of these new perturbed curves, and $z_{*,N}$ for that of the smooth reference approximations. The preceding construction and normalization give all the required initial convergence and a uniform bound $Q_b$ for $1+\|B_N^0\|_{X_p}+\|B_{*,N}^0\|_{X_p}$. Both families lie in the same fixed geometric neighborhood for large $N$. The identities and estimates for the initial time derivatives of Proposition~\ref{prop:negative-production}, which were proved with $a_N$ explicit, now give
\begin{equation}\label{eq:fixed-production}
 \mathcal F_0(B_N^0)(0)-\mathcal F_0(B_{*,N}^0)(0)\longrightarrow i\kappa_\psi.
\end{equation}
In fact the errors in the imaginary and real parts are bounded by $C(\mu_{2,N}+N^{-1})$ and $C(\mu_{1,N}+N^{-1})$, respectively. Both vanish by continuity of the reference tangent.

Choose a fixed radius $\rho>0$ about $B_*^0$ in the uniform norm on which the common bounds on the chord--arc constant and the parametrization speed and the estimates of Section~\ref{subsec:short-taylor} hold. For large $N$ both initial derivatives are within $\rho/4$ of $B_*^0$. Lemma~\ref{lem:negative-taylor} gives a critical bound $2Q_b$ and displacement at most $2C_\infty Q_b t$ in the uniform norm, with constants common to both families. Taking
\[
 t_0\le\min\{c_0/Q_b,\rho/(8C_\infty Q_b),1/(8C_\infty Q_b)\}
\]
within the critical reference existence interval keeps the derivatives within $\rho/2$ of $B_*^0$ throughout $[0,t_0]$. At $s=0$ the two derivatives are initially $1$ and remain in $|v-1|<1/2$. Each Taylor remainder is bounded by $C_R Q_b^2t^2$. For the unit tangents $U_N=B_N/|B_N|$ and $U_{*,N}=B_{*,N}/|B_{*,N}|$, use the expansion
\[
 \operatorname{Im}\frac{1+w}{|1+w|}=\operatorname{Im}w+O(|w|^2),\qquad |w|<1/2.
\]
It follows from \eqref{eq:fixed-production} that for some $e_N\to0$ and $C_b$ independent of $N$ and $t$,
\begin{equation}\label{eq:fixed-angular}
 \operatorname{Im}(U_N(t,0)-U_{*,N}(t,0))
 \ge t(\kappa_\psi-e_N)-C_bt^2,\qquad 0\le t\le t_0.
\end{equation}
Reduce $t_0$ further so that $C_bt_0\le\kappa_\psi/4$. The smooth reference data converge in $X_p$ in the fixed Lagrangian parametrization, so Theorem~\ref{thm:critical-local} gives convergence of $z_{*,N}$ to $z_*$ in $C([0,t_0];C^1)$. Write $\delta_N=\sup_{0\le t\le t_0}\|U_{*,N}(t)-U_*(t)\|_\infty\to0$. Then
\begin{equation}\label{eq:fixed-material-gap}
 \operatorname{Im}(U_N(t,0)-U_*(t,0))\ge (3\kappa_\psi/4-e_N)t-\delta_N,
 \qquad 0\le t\le t_0.
\end{equation}
In particular, for any fixed $t_1\in(0,t_0]$, choosing $|e_N|\le\kappa_\psi/8$ and $\delta_N\le\kappa_\psi t_1/8$ gives a lower bound $\kappa_\psi t_1/2$ for all $t\in[t_1,t_0]$ at once.

To rule out a reparametrization that removes the gap, we first show that the two marked points converge to one another. The initial embeddings converge uniformly and their interiors lie in a common ball. For any point off the limiting boundary the straight homotopy from $z_N^0$ to $z_*^0$ avoids that point for all sufficiently large $N$, so the winding numbers agree. Since the limiting boundary has area zero, dominated convergence gives $\mathbf1_{\Omega_N^0}\to\mathbf1_{\Omega_*^0}$ in $L^1(\RR^2)$. Proposition~\ref{prop:ambient-convergence} gives local uniform convergence of the Yudovich flows on $[0,t_0]$. The initial points at $s=0$ coincide, so
\begin{equation}\label{eq:fixed-position}
 \sup_{0\le t\le t_0}|z_N(t,0)-z_*(t,0)|\longrightarrow0.
\end{equation}

The reference is a continuous critical solution in Lagrangian coordinates on $[0,t_0]$. Its chord--arc lower bound has a positive minimum on that interval, and its unit tangent is jointly continuous in time and label. Therefore the spatial modulus
\[
 \widetilde\varrho_*(r)=\sup_{\substack{0\le t\le t_0\\
 |z_*(t,s)-z_*(t,v)|\le r}}|U_*(t,s)-U_*(t,v)|
\]
tends to zero as $r\downarrow0$: the chord--arc lower bound implies that the parameter distance is bounded by a constant times $r$, and joint continuity on the compact time--parameter domain gives a uniform modulus. Fix $0<t_1\le t_0$ and choose $\eta_{t_1}>0$ with
\[
 \eta_{t_1}+\widetilde\varrho_*(2\eta_{t_1})<\kappa_\psi t_1/4.
\]
For all sufficiently large $N$, uniformly on $[t_1,t_0]$, the two transported marked points are less than $\eta_{t_1}$ apart by \eqref{eq:fixed-position}, while their unit tangents differ by at least $\kappa_\psi t_1/2$ by \eqref{eq:fixed-material-gap}. If at any such time an orientation-preserving reparametrization $\varphi$ makes the sum in \eqref{eq:geometric-distance} smaller than $\eta_{t_1}$, then $z_*(t,\varphi(0))$ lies within $2\eta_{t_1}$ of $z_*(t,0)$. The triangle inequality bounds the tangent difference at the two transported marked points by $\eta_{t_1}+\widetilde\varrho_*(2\eta_{t_1})$, a contradiction. Consequently
\begin{equation}\label{eq:fixed-geometric-gap}
 \liminf_{N\to\infty}\ \inf_{t\in[t_1,t_0]}d_{C^1}^{\rm geom}(\Gamma_N(t),\Gamma_*(t))\ge\eta_{t_1}>0.
\end{equation}
Only the lower bound and the threshold in $N$ depend on $t_1$. For smooth reference data, the choice $p=2$ in the dynamical estimates gives the same $t_0$ for all admissible pairs $(p,q)$. This completes the proof of Theorem~\ref{thm:main-instability}.

The two constructions differ in their behavior near $t=0$. For $A_N=1$, the Taylor estimate gives $\|U_N(t)-U_N(0)\|_\infty\le Ct$ uniformly, and the same bound holds for the reference. The velocity bound and convergence at time zero therefore give
\[
 \limsup_{N\to\infty}d_{C^1}^{\rm geom}(\Gamma_N(t),\Gamma_*(t))\le Ct.
\]
Thus the gap in part (ii) must shrink as $t_1\downarrow0$. For $A_N=\log(N+1)$, the Taylor remainder $O(t^2 A_N^2)$ gives useful control on the shorter scale $t\asymp A_N^{-1}$. In both cases strong convergence in $X_p$ of the initial contour derivatives would force convergence of the initial time derivatives by \eqref{eq:cauchy-physical-lip}, contradicting Proposition~\ref{prop:negative-production}.

\appendix
\numberwithin{equation}{section}
\section{Stability of Yudovich flows}\label{supp:ambient}
We record the flow stability statement used in the identification of the contour solution and in the comparison of the positions of marked points in Section~\ref{sec:multiscale-instability}. It involves only bounded-vorticity estimates and does not assume critical boundary regularity.
\begin{proposition}[Stability of Yudovich flows]\label{prop:ambient-convergence}
Let $\Omega_{0,n}$ and $\Omega_0$ be bounded domains contained in a common ball with $\mathbf1_{\Omega_{0,n}}\to\mathbf1_{\Omega_0}$ in $L^1$. On every compact time interval, the associated Yudovich flows and their inverses converge locally uniformly, the indicators converge in $C([0,T];L^1(\RR^2))$ for each finite $T$, and the velocities converge uniformly in time and space on these intervals.
\end{proposition}
\begin{proof}
The estimates $|K_{\rm BS}(x)|\le C/|x|$ and $|DK_{\rm BS}(x)|\le C/|x|^2$, together with area preservation, give uniform velocity bounds. To estimate a velocity increment of size $0<h<1/2$, split the integral at radius $2h$ and at a fixed radius. The inner integral is $O(h)$, the middle integral is $O(h\log(1/h))$, and the outer integral is $O(h)$ by the derivative bound on the kernel and the common area bound. This gives the modulus $Ch\log(e/h)$.

The supports remain in a common ball on each finite time interval. Osgood's inequality gives common spatial moduli for the flows and their inverses. The forward flows are Lipschitz in time, with a common constant $V$. If $\omega_*$ is a common spatial modulus for the inverses, applying $X_n(t)^{-1}$ to $x$ and $X_n(t,X_n(s)^{-1}(x))$ shows that
\[
 |X_n(t)^{-1}(x)-X_n(s)^{-1}(x)|\le \omega_*(V|t-s|).
\]
Thus both families are equicontinuous in time. Arzel\`a--Ascoli yields locally uniform subsequential limits $Y,Z$. The uniform displacement bound permits passage to the limit in the inverse identities, so $Y$ and $Z$ are mutual inverses. Testing the area-preservation identities against compactly supported continuous functions shows that the limits also preserve area.

The indicators $\omega_n=\mathbf1_{\Omega_{0,n}}\circ X_n^{-1}$ converge to $\omega=\mathbf1_{\Omega_0}\circ Z$ uniformly in time in $L^1$. Replacing the initial indicator gives an error bounded by the initial $L^1$ difference, and approximating $\mathbf1_{\Omega_0}$ in $L^1$ by a compactly supported continuous function reduces the remaining difference to local uniform convergence of the inverses. For any $\delta>0$ splitting the velocity convolution gives
\[
 \|u_n-u\|_\infty\le C\delta+C\delta^{-1}\|\omega_n-\omega\|_1.
\]
First let $n\to\infty$ and then $\delta\downarrow0$. The limiting flow identity and weak transport equation identify $(Y,\omega)$ with the physical Yudovich solution by uniqueness \cite{Y1963}. All subsequences have the same limit. This proves the assertion and, by the common spatial modulus, convergence of the positions of the transported boundary points for uniformly convergent initial contours.
\end{proof}

\section{Quantitative high-frequency tails}\label{app:spectral-tails}
The critical continuation criterion also yields uniform decay of the high-frequency tails. The following quantitative form is obtained directly by comparing the solution with evolutions of truncated initial data; it does not use compactness at the maximal time as a hypothesis.
\begin{proposition}[Uniform control of high-frequency tails]
Assume (ii) of Theorem~\ref{thm:critical-continuation}. For $1/p<\theta<1$, put $\alpha=\theta-1/p$. With the fixed dyadic partition write
\[
 \mathfrak T_J[f]=\sum_{j>J}2^{j/p}\|\Delta_j f\|_p,\qquad
 \mathfrak T_J(t)=\mathfrak T_J[B(t)].
\]
There are a fixed integer $k_0$ (depending only on the partition) and a constant $C=C(p,\theta,c_*,K_*,T_*)$ (also depending on the partition) such that, for every sufficiently large $N$ and $J>N$,
\begin{equation}\label{eq:cauchy-tail-estimate}
 \sup_{t<T_*}\mathfrak T_J(t)
 \le C\left[\mathfrak T_{N-k_0}(0)+2^{-\alpha(J-N)}(1+\|B_0\|_{X_p})\right].
\end{equation}
The threshold on $N$ may depend on the initial tail. In particular the tails vanish uniformly as $J\to\infty$, by taking $N=\lfloor J/2\rfloor$.
\end{proposition}
\begin{proof}
We prove the quantitative tail conclusion under (ii), without assuming compactness of the original trajectory up to $T_*$. Let $1/p<\theta<1$, $\alpha=\theta-1/p$, and take $B_{0,N}=S_NB_0$, where $S_N=\sum_{j=0}^N\Delta_j$ is a smooth low-frequency cutoff of the fixed dyadic decomposition, preserving zero mean. With a fixed integer $k_0$ depending only on the partition,
\[
 \|B_{0,N}-B_0\|_{X_p}\le C\mathfrak T_{N-k_0}(0),\qquad
 \|B_{0,N}\|_{X_p^\theta}\le C2^{\alpha N}\|B_0\|_{X_p}.
\]
These estimates follow from finite dyadic overlap and the support of $S_N$ in frequencies $\lesssim2^N$. For $N$ large, the primitive of $B_{0,N}$ with the original mean is a positively oriented embedding by convergence of its derivative in $C^0$. Let $B^{(N)}$ be its critical solution. While the approximate chord--arc lower bound is at least $c_*/2$ and its $X_p$ norm is at most $K_*+1$, \eqref{eq:cauchy-physical-lip} gives
\[
 \|B^{(N)}(t)-B(t)\|_{X_p}
 \le C_{T_*}\mathfrak T_{N-k_0}(0).
\]
The right side is small for $N$ sufficiently large, so this estimate strictly improves both margins (use the $X_p$ embedding in $C^0$ for the chord). A first-exit argument and the already proved implication (ii)$\Rightarrow$(i), applied to the approximate trajectory if its existence ended earlier, give the estimate for all $t<T_*$. The constants are independent of $N$.

To propagate the higher norm, solve the equation with vector field \eqref{eq:cauchy-euler-vector-field} in $X_p^\theta$. Its solution agrees with the critical solution by uniqueness in $X_p$. On their common interval \eqref{eq:cauchy-higher-tame} gives
\[
 1+\|B^{(N)}(t)\|_{X_p^\theta}
 \le C_{T_*}2^{\alpha N}(1+\|B_0\|_{X_p}).
\]
If the higher-regularity solution ended earlier, the bound on the field would give a strong $X_p^\theta$ limit with the common positive chord--arc lower bound, at which the local equation can be restarted. This justifies the bound on the full interval. Finally, the tail seminorm is bounded by a fixed multiple of the $X_p$ norm, and
$\mathfrak T_J[B^{(N)}(t)]\le C2^{-\alpha J}\|B^{(N)}(t)\|_{X_p^\theta}$. The triangle inequality gives \eqref{eq:cauchy-tail-estimate}. Taking $N=\lfloor J/2\rfloor$ proves uniform decay. Only the threshold for $N$ depends on the initial tail.
\end{proof}

\section{Comparison with modulus-of-continuity classes}\label{sec:modulus-comparison}
Even a Dini modulus of continuity with faster logarithmic decay need not imply the critical Besov condition. The following lacunary example, together with Proposition~\ref{prop:critical-nondini}, shows that the sufficient conditions in Lee \cite{Lee2025} and those used here are not nested.
\begin{proposition}[A logarithmic modulus outside every $X_p$]\label{prop:logmod-outside-besov}
Let $\sigma>3$ and $\varphi(r)=[\log(e/r)]^{-\sigma}$ for $0<r\le1$. There is a positively oriented regular Jordan curve, arbitrarily close to the circle in $C^1$, with a parametrization $z$ such that $z$ and its Hilbert transform belong to $C^{1,\varphi}$. Its intrinsic unit tangent has modulus at most $C\varphi$ and lies outside $X_p$ for every $1<p<\infty$.
\end{proposition}
\begin{proof}
Let
\[
 f(s)=\sum_{j\ge j_0}j^{-\sigma-1}\cos(2^{3j}s),
 \quad F_0(s)=\sum_{j\ge j_0}j^{-\sigma-1}2^{-3j}\sin(2^{3j}s).
\]
Both $f$ and its Hilbert transform have modulus bounded by $C(\log(e/r))^{-\sigma}$. To see this, split frequencies below and above $2^{3m}$ when $r\asymp2^{-3m}$. The low-frequency increments are bounded by $O(m^{-\sigma-1})$, while the high-frequency tail is $O(m^{-\sigma})$. The same argument applies to the sine series. Write $m_k(n)$ for the Fourier symbol of $\Delta_k$. The partition of unity and finite overlap give an index $k_j$ with $|k_j-3j|\le C$ and $|m_{k_j}(2^{3j})|\ge c>0$. At this frequency,
\[
 \bigl|\widehat{\Delta_{k_j}f}(2^{3j})\bigr|
 =\frac12|m_{k_j}(2^{3j})|j^{-\sigma-1}.
\]
The bound of a Fourier coefficient by the $L^p$ norm implies $\|\Delta_{k_j}f\|_p\ge c_pj^{-\sigma-1}$. Since the indices $k_j$ have bounded multiplicity,
\[
 \sum_k2^{k/p}\|\Delta_kf\|_p
 \ge c_p\sum_j2^{3j/p}j^{-\sigma-1}=\infty
\]
for every finite $p$.

For small $\varepsilon>0$ put $R(s)=1+\varepsilon F_0(s)>1/2$ and $z(s)=R(s)e^{is}$. This is an embedded radial graph with derivative $z_s(s)=e^{is}(\varepsilon f(s)+iR(s))$. Apart from the mode at frequency $1$, the only frequencies of $z_s$ and its Hilbert transform are $1\pm 2^{3j}$, with coefficients $O(\varepsilon j^{-\sigma-1})$. The same frequency split therefore gives the stated bound for both derivatives. The same modulus holds up to a constant for the unit tangent in normalized arclength, since $|z_s|\ge 1/2$ and $\varphi(Cr)\lesssim_C\varphi(r)$ for small $r$. If the intrinsic unit tangent belonged to some $X_p$, composition with the arclength map would give $U=z_s/|z_s|\in X_p$. With $W=e^{-is}U$, the imaginary part of $W$ is bounded below and
\[
 f=\frac R\varepsilon\frac{\operatorname{Re}W}{\operatorname{Im}W}.
\]
Since $R\in W^{1,\infty}\subset X_p$ and $X_p$ is an algebra stable under smooth composition on nonvanishing ranges, this would imply $f\in X_p$, a contradiction.
\end{proof}

For this parametrization Lee's Theorem~1 \cite{Lee2025} applies with $\varphi(r)=[\log(e/r)]^{-\sigma}$. For his Theorem~2, the geometric tangent modulus at small scales is bounded by $\psi_0=C\varphi$, with induced modulus
\[
 \psi(r)=\int_0^r\frac{\psi_0(v)}{v}\,dv
 =\frac{C}{\sigma-1}[\log(e/r)]^{1-\sigma}.
\]
These formulas concern small scales and the moduli may be extended away from zero. Both logarithmic exponents, $\sigma$ and $\sigma-1$, exceed the threshold $2$ in the examples following conditions (A1)--(A3) of \cite{Lee2025}. Conversely, for the curve in Proposition~\ref{prop:critical-nondini}, any regular $C^{1,\varphi}$ parametrization with $\varphi$ satisfying (A1) would have a Dini unit tangent after normalization and a bi-Lipschitz change of variable. This contradicts the proposition. The integral defining the induced modulus in Lee's Theorem~2 diverges as well. Thus the intrinsic critical class and the sufficient modulus classes considered in \cite{Lee2025} are not nested.

\section{A static obstruction to gradient bounds in Lagrangian coordinates}\label{supp:normalization}
The norm of the contour derivative is sensitive to how the boundary is parametrized. The example below keeps this norm bounded while the minimum of $|B|$ degenerates. It explains why a static gradient estimate in terms of that norm alone cannot replace the intrinsic estimate of Section~\ref{sec:intrinsic-main}.
\begin{remark}[Why the normalization matters]\label{rem:intrinsic-material-obstruction}
Parametrize each side of the unit square on a parameter interval of equal length, using the cubic $3v^2-2v^3$ after rescaling the interval to $[0,1]$. The periodic parametrization is $C^{1,1}$ and its derivative vanishes precisely at the vertices. Convolve with a nonnegative smooth periodic mollifier, positive inside its support. For small support the resulting curves are smooth embeddings. Away from the vertices the derivative points along a side. Near a vertex it is a nonzero nonnegative combination of the two adjacent directions, so the rounded arcs are monotone in disjoint corner neighborhoods. The derivatives are uniformly Lipschitz and hence bounded in $X_p$ for each $1<p<\infty$, while the minimum of $|B|$ tends to zero.

The indicators converge almost everywhere by stability of winding numbers off the square boundary. Local integrability of the Biot--Savart kernel gives pointwise convergence of the velocities.

A uniform Lipschitz bound would pass to the limit. Yet at $(-r,-r)$ the mixed derivative of the Green potential of $[0,1]^2$ has size at least $c\log(1/r)$ for small $r$. The integrand is positive and proportional to $(r+y_1)(r+y_2)/((r+y_1)^2+(r+y_2)^2)^2$. Integrate over $2r<y_1<1/2$, $y_1<y_2<2y_1$. Thus the norm of the contour derivative alone gives no uniform static gradient bound. Whether it suffices for continuation along a single trajectory remains open here.
\end{remark}

\section{Static obstruction to a logarithmic gradient estimate}\label{supp:static-log}
Even if the geometry stays uniformly nondegenerate, the gradient may grow linearly in the intrinsic Besov norm. Rounded squares provide a family on which this growth can be measured explicitly.
\begin{remark}[Rounded squares and linear growth]\label{rem:critical-log-obstruction}
Let $\Omega_\delta=\operatorname{int}([\delta,1-\delta]^2+\overline B(0,\delta))$ for $0<\delta<1/16$. Its convex $C^{1,1}$ boundary $\Gamma_\delta$ consists of four straight segments joined by quarter circles. Length and chord--arc distortion are uniformly controlled: any arc of length at most $1/4$ meets at most one corner, so its tangents project by at least $1/\sqrt2$ on a common direction. For longer shortest arcs the endpoints stay uniformly separated by compactness, since the normalized parametrizations converge uniformly to the arclength parametrization of the square. The bounds on the chord--arc constant and the parametrization speed give a common upper Ahlfors bound by the disk estimate in Lemma~\ref{lem:physical-cauchy-dependence}.

The unit tangent $\tau_\delta$ as a function of normalized arclength has total variation $2\pi$ and derivative of size at most $C/\delta$ on a set of length $O(\delta)$, zero elsewhere. The derivative estimate and the $L^1$ translation bound for functions of bounded variation, combined with $|\tau_\delta|=1$, give $\|\delta_h\tau_\delta\|_p\le C_p\min(h\delta^{1/p-1},h^{1/p})$ for $0<h\le1$. Splitting the difference norm at $h=\delta$ yields $\mathcal K_p(\Gamma_\delta)\le C_p(1+\log(1/\delta))$.

At $(-\delta,-\delta)$ the mixed derivative of the Green potential has an integrand of fixed sign over the entire domain. The region $2\delta<y_1<1/4$, $y_1<y_2<2y_1$ lies inside the patch and contributes at least $c\log(1/\delta)-C$, as in Remark~\ref{rem:intrinsic-material-obstruction}. Thus $\lambda_\delta\ge c\log(1/\delta)-C$. Combining this lower bound with Proposition~\ref{prop:intrinsic-critical-gradient} and the preceding estimate for $\mathcal K_p$ gives
\[
 \lambda_\delta\asymp_p\mathcal K_p(\Gamma_\delta)\asymp_p\log(1/\delta)
 \qquad(\delta\downarrow0).
\]
This rules out any sublinear static gradient bound in $\mathcal K_p$, even after normalizing the area by dilation. It leaves room for cancellations in the projected equation \eqref{eq:intrinsic-tangent-transport}.
\end{remark}

\end{document}